\documentclass[11pt]{amsart}
\usepackage{amsmath,amssymb,amsthm,graphicx, url, import,verbatim, float,ulem, epsfig,epstopdf,caption, xcolor} 
\usepackage{enumerate}
\usepackage{xcolor, relsize}
\usepackage{amsmath,amssymb,amsthm,mathtools}
\usepackage{enumitem}
\usepackage{microtype}
\usepackage{needspace}
\usepackage{xcolor}
\usepackage[colorlinks=true,linkcolor=blue!55!black,citecolor=blue!55!black,urlcolor=blue!55!black]{hyperref}
\allowdisplaybreaks
\newcommand{\PSL}{\mathrm{PSL}_2(\mathbb C)}
\newcommand{\SL}{\mathrm{SL}_2(\mathbb C)}
\newcommand{\Vol}{\operatorname{Vol}}
\newcommand{\vol}{\operatorname{vol}}
\newcommand{\HV}{\operatorname{HV}}

\newcommand{\cV}{\mathcal V}

\newcommand{\RT}{\operatorname{RT}}
\newcommand{\TV}{\operatorname{TV}}

\theoremstyle{plain}
\newtheorem{theorem}{Theorem}[section]
\newtheorem{proposition}[theorem]{Proposition}
\newtheorem{lemma}[theorem]{Lemma}
\newtheorem{corollary}[theorem]{Corollary}
\newtheorem{conjecture}[theorem]{Conjecture}
\theoremstyle{remark}
\newtheorem{remark}[theorem]{Remark}
\newtheorem{definition}[theorem]{Definition}
\setlist[enumerate]{leftmargin=2.1em,itemsep=0.25em,topsep=0.35em}

\title{Asymptotics of Turaev--Viro invariants and $\PSL$-representation volumes}
\author{Efstratia Kalfagianni}
\author{Shashini Marasinghe}
\author{Ka Ho Wong}
\date{}
\begin{document}
\begin{abstract} The extended Chen-Yang volume conjecture, stated in \cite{DKGromov}, asserts that  the large-$r$ growth of the
$SO(3)$ Turaev--Viro 3-manifold invariants recovers the full simplicial volume of the manifold. 
We provide conditions, in terms of colored Jones knot polynomials, under which this  conjecture holds under
 the operation of gluing two knot complements along their boundary tori.
We prove the extended Chen-Yang volume conjecture for two infinite families of closed $3$-manifolds obtained by gluing two figure-eight knot exteriors or by
gluing a figure-eight knot exterior to a trefoil exterior. Apart from doubles of manifolds with toroidal boundary,
these are, to our knowledge, the first examples of closed
$3$-manifolds with nontrivial toroidal decompositions  for which
this extended conjecture has been verified.
We also prove that for every manifold
in these families,  the maximal $\SL$ and $\PSL$ representation volumes are strictly
smaller than the simplicial volume. For some 
of our examples every $\PSL$-representation has volume zero whereas the exponential growth of the Turaev-Viro invariants is the non-zero
simplicial volume.

\end{abstract}



\maketitle

\tableofcontents

\section{Introduction}
Let $M$ be a compact, oriented, irreducible $3$-manifold with empty or toroidal
boundary.  By the geometrization theorem and the Jaco-Shalen-Johannson theory 
there is a canonical
 collection
$\mathcal T$ of disjointly embedded essential tori such
that every component of $M\setminus\setminus\mathcal T$ is either hyperbolic or
a Seifert fibered manifold. The interior of every hyperbolic component admits a complete hyperbolic metric of  finite volume.
By  Mostow-Prasad rigidity this hyperbolic metric is essentially unique. The simplicial volume of $M$, denoted by $\Vol(M)$, is defined to be the sum of the volumes of the hyperbolic components of
 $M\setminus\setminus\mathcal T$.  We have
$\Vol(M)=v_3\lVert M\rVert$, 
where $\lVert M\rVert$ denotes the Gromov norm and  \(v_3\approx 1.01494\) is the volume of a regular ideal tetrahedron in \(\mathbb{H}^3\). 
 In particular,
$\Vol(M)=0$ when the canonical toroidal decomposition has no hyperbolic pieces~\cite{Gromov, Thurston}.

For a closed oriented $3$-manifold $M$ and a representation
$\rho:\pi_1(M)\to\PSL$, one can define the volume of $\rho$, denoted
$\vol_{\PSL}(M,\rho)\in\mathbb R$.  It is known that as  $\rho$ varies over all
representations $\pi_1(M)\to\PSL$, these volumes take only finitely many
values.  Thus one can define the $\PSL$-representation volume of
$M$, denoted by $\HV_{\PSL}(M)$, as the maximum of the absolute values of
these finitely many numbers.
Similarly, using the projection $\SL\to\PSL$, one defines the  $\SL$-representation volume
$ \HV_{\SL}(M)$.
These invariants satisfy
$$ \HV_{\SL}(M)\leq \HV_{\PSL}(M)\leq \Vol(M).$$
For hyperbolic 3-manifolds we have $\HV_{\PSL}(M)= \Vol(M)$, while for Seifert fibered 3-manifolds both volumes are equal to zero.
Hence the  3-manifolds for which the representation volume may be strictly less than the simplicial volume are those with non-trivial canonical toroidal decompositions \cite{DLW, Francaviglia}.

The closed 3-manifolds we study in this paper are obtained by gluing complements of knots in $S^3$ along their boundary tori.
For a knot  $K\subset S^3$, let
$E_K=S^3\setminus\operatorname{int}N(K)$ denote its exterior. We orient $E_K$  by the orientation induced from $S^3$,
and orient $\partial E_K$ by the induced boundary orientation. Given oriented knot complements
$E_1,E_2$ 
and an orientation-reversing homeomorphism
$\psi:\partial E_1\to\partial E_2$, set
$M_\psi:=E_1\cup_\psi E_2$.
\smallskip

For an odd integer $r\geq 3$ and the root of unity
$ q=e^{2\pi i/r}$,
let $\TV_r(M;q)$ denote the $SO(3)$ Turaev--Viro invariant of $M$.  These
invariants were originally defined as state sums on triangulations
of $3$-manifolds \cite{TuraevViro1992}. However the invariants can also be constructed from the $SO(3)$ Reshetikhin--Turaev topological quantum field theory \cite{ReTu, BHMV1995, Roberts1995} and this is the viewpoint we will use in the current paper.

Chen and Yang~\cite{chenyang2018vol} conjectured that, for a finite-volume
hyperbolic $3$-manifold $M$, the Turaev--Viro invariants grow exponentially with $r$ and the  growth rate determines
the hyperbolic volume of $M$.
Their conjecture has
 been proved for many classes and examples of hyperbolic $3$-manifolds,
both cusped and closed. The reader is referred to 
\cite{Bel, DKY2018, growth6j, CZ, CZ1, CZ2, GMWY, MengWuYangYang2026, Ohtsuki2018, WongYang2025} and references therein.
In~\cite{DKGromov}, 
Detcherry and
Kalfagianni proposed the following generalization of the
Turaev--Viro volume conjecture:
\begin{conjecture}
\label{eq:DK-conjecture-intro}
For every compact oriented $3$-manifold $M$ with empty or toroidal
boundary, we have
\[
\limsup_{\substack{r\to\infty\\ r\ \mathrm{odd}}}
\frac{2\pi}{r}\log TV_r(M;e^{2\pi i/r})
=
v_3\|M\|
=
\operatorname{Vol}(M).
\]
\end{conjecture}

This extended Chen-Yang conjecture was also verified for families of
cusped $3$-manifolds with nontrivial toroidal decompositions
\cite{DKGromov, KumarMelby2022, KumarMelby2023, WongWhiteheadChains, WongGeometricDecomposition},  for Seifert 3-manifolds with non-empty boundary or admitting an orientation-reversing involution and for certain
plumbed graph-manifolds with non-empty boundary \cite{DetcherryKalfagianniMarasinghe}.

We prove the following.
\begin{theorem}\label{thm:intro-double}
Let
$E_1,E_2$ be oriented copies of the figure-eight knot exterior $E_{4_1}$.
For every orientation-reversing homeomorphism
$\psi:\partial E_1\to\partial E_2$, we have
$ \HV_{\PSL}(M_\psi)
 <\Vol(M_\psi)=4v_3$,
and
\[
 \lim_{\substack{r\to\infty\\ r\text{ odd}}}
 \frac{2\pi}{r}\log\TV_r(M_\psi;e^{2\pi i/r})
 =\Vol(M_\psi).
\]
\end{theorem}

To describe the second family we consider, let $E_{3_1}$ be the right-handed  trefoil
exterior.  For every orientation-reversing homeomorphism
$\psi:\partial E_{4_1}\to\partial E_{3_1}$, set
$N_\psi:=E_{4_1}\cup_\psi E_{3_1}$.

\begin{theorem}\label{thm:intro-mixed}
For every orientation-reversing homeomorphism
$\psi:\partial E_{4_1}\to\partial E_{3_1}$, we have
$\HV_{\PSL}(N_\psi) <\Vol(N_\psi)=2v_3$,
and
\[
 \lim_{\substack{r\to\infty\\ r\text{ odd}}}
 \frac{2\pi}{r}\log\TV_r(N_\psi;e^{2\pi i/r})
 =\Vol(N_\psi)=2v_3.
\]
\end{theorem}

The 3-manifold families in Theorems~ \ref{thm:intro-double} and \ref{thm:intro-mixed} contain infinitely many pairwise non-homeomorphic manifolds (Remark \ref{different}).
We  note that the family of manifolds of Theorem \ref{thm:intro-mixed}
also contains examples for which the representation volume is zero (Proposition \ref{prop:zero-volume}).
Hence we obtain the following:

\begin{corollary} There exist closed oriented 3-manifolds $N$ such that
$ \HV_{\SL}(N)=\HV_{\PSL}(N)=0$ and
\[
 \lim_{\substack{r\to\infty\\ r\text{ odd}}}
 \frac{2\pi}{r}\log\TV_r(N ;e^{2\pi i/r})
 =\Vol(N)=2v_3>0.
\]
\end{corollary}

For a compact oriented 3-manifold $M$ with incompressible  toroidal boundary let $M^{*}$ denote $M$ with the opposite  orientation. The double $D(M)$ is obtained by identifying
$M$ with $M^{*}$  via the identity map $\partial  M \longrightarrow  \partial  M^{*}$. As noted in \cite{DKY2018}, if $M$ satisfies
the extended Chen-Yang  volume conjecture then so does $D(M)$.  To the best of our knowledge, before the results of this paper, the only known closed 3-manifolds with nontrivial toroidal decompositions for which the conjecture had been verified were doubles of manifolds satisfying the conjecture.

To prove Theorems~ \ref{thm:intro-double} and \ref{thm:intro-mixed}  we introduce a new method for approaching Conjecture \ref{eq:DK-conjecture-intro} for closed 3-manifolds with non-trivial toroidal decompositions.
Roughly speaking, our result gives conditions under which
Conjecture~\ref{eq:DK-conjecture-intro} is preserved when two non-trivial
knot exteriors are glued along their boundary tori.
More specifically, we  show that if the colored Jones polynomials of two knots  satisfy certain asymptotic conditions, then any \(3\)-manifold obtained by gluing their complements also satisfies Conjecture  \ref{eq:DK-conjecture-intro}. See Theorem \ref{thm:gluing-criterion}.  

For the proof of Theorem~\ref{thm:gluing-criterion}, we first embed the torus TQFT space $\operatorname{RT}_r(T^2)$ isometrically into the Hilbert space $L^2(\mathbb R_{\geq 0})$ of square-integrable functions from $[0,\infty)$ to $\mathbb C$.
In this setting, the TQFT pairing associated to a gluing can be viewed as an integral, and Gaussian approximation techniques can be used to study the asymptotic behavior of the corresponding Reshetikhin--Turaev invariants.
The idea of realizing the torus TQFT spaces inside an $L^2$-space has appeared previously in
the literature.  
In \cite{FreedmanKrushkal2006}, Freedman and Krushkal embed the $SU(2)$ torus
TQFT spaces, at the root of unity $A=e^{\pi i/(2r)}$, into an $L^2$-space in order to study
the asymptotic behavior of the quantum representations of the torus mapping class group.
Here we adapt this construction to the odd-level $SO(3)$ theory at
$A_r=e^{\pi i/r}$.  To the best of our knowledge, the use of this $L^2$-realization in the study of the volume conjecture for manifolds is new.  More generally, the proof of
Theorem~\ref{thm:gluing-criterion} applies to the gluing of two compact $3$-manifolds with
incompressible torus boundary, with the colored Jones polynomials replaced by the corresponding relative
Reshetikhin--Turaev invariants, provided the resulting normalized boundary states satisfy
the analogous asymptotic hypotheses. See Section \ref{sec:remarks} for more discussion.

We have the following generalization of Theorems~ \ref{thm:intro-double} and \ref{thm:intro-mixed}:

\begin{theorem} \label{combined}
Let $K_2\subset S^3$ be a hyperbolic knot, and let $K_1\subset S^3$ be either
a hyperbolic knot or a nontrivial torus knot. Suppose that $K_1$ and $K_2$, in some order,
satisfy the hypotheses of Theorem~\ref{thm:gluing-criterion}. Then, for every orientation-reversing
homeomorphism
$\psi:\partial E_{K_1}\longrightarrow \partial E_{K_2}$,
the manifold $M_\psi:=E_{K_1}\cup_\psi E_{K_2}$ satisfies
$HV_{\PSL}(M_\psi)<\Vol(M_\psi)$,
and
\[
\lim_{\substack{r\to\infty\\ r\ {\rm odd}}}
\frac{2\pi}{r}\log TV_r(M_\psi;e^{2\pi i/r})
=
\Vol(M_\psi).
\]
\end{theorem}

In \cite{Witten2011}, Witten developed a framework for studying 3-manifold invariants obtained by analytic continuation of Chern--Simons theory. Roughly speaking, he expresses these invariants in terms of contributions associated with complex flat connections on 3-manifolds. For the manifolds $E_{4_1}$ and $E_{3_1}$, he examines which flat connections contribute and how their contributions are reflected in the asymptotic behavior of the analytically continued knot invariants.  In the case of $E_{4_1}$,  these asymptotics also determine the hyperbolic volume. 

The representation volumes appearing here are naturally associated with the same type of flat connections that enter Witten's framework.  Our
work  points to an instance of discrepancy between the classical and quantum pictures under gluing  3-manifolds along incompressible tori. Namely, we construct  closed 3-manifolds whose Turaev--Viro invariants at integer levels, evaluated at the root of unity $e^{2\pi i/r}$, grow exponentially with growth rate given by the simplicial volume, even though all $\PSL$-representation volumes are strictly smaller than the simplicial volume. In fact, the exponential growth of $TV_r(N;e^{2\pi i/r})$ detects simplicial volume even when all $\PSL$-representation volumes vanish. It would be interesting to understand whether the framework of  \cite{Witten2011} can shed light on the growth phenomena of the quantum invariants established here.

The paper is organized as follows:  In Section \ref{part:representation} we recall some basic facts and results about $\SL$ and $\PSL$-representation volumes of closed and cusped 3-manifolds that we will need in this paper.
In
Section~\ref{sec:rep-double-figure8}  we study closed 3-manifolds obtained by gluing two hyperbolic knot complements along their toroidal boundary.
We show that the maximal $ \PSL$ and $\SL$
representation volumes of these manifolds are strictly less than their simplicial volume.

 In Section
\ref{sec:rep-torus-figure8}  we study $3$-manifolds obtained by gluing the complement
of a hyperbolic knot to the complement of a nontrivial torus knot.
We also give such  examples with
zero representation volume.

In Section \ref{part:quantum} we recall properties and results from the $SO(3)$-Reshetikhin-Turaev Topological Quantum Field Theory that we use in this paper.
In particular, we recall how the Turaev-Viro invariants of closed 3-manifolds can be obtained from this theory.

Section~\ref{embedding} establishes the general gluing criterion
for the volume conjecture of 3-manifolds obtained by gluing knot complements along their boundary torus. Then we combine it with results from Sections
\ref{sec:rep-double-figure8}  and \ref{sec:rep-torus-figure8}  
to derive Theorem~\ref{combined}.

Sections~\ref{sec:quantum-double-figure8} and
\ref{sec:quantum-trefoil-figure8} study the asymptotics of the Turaev-Viro invariants  of the families constructed in Sections~\ref{sec:rep-double-figure8} and  \ref{sec:rep-torus-figure8}
and they establish the volume conjecture for them.
 
Section \ref{sec:remarks} discusses further applications and possible extensions of the gluing criterion, including additional examples to which it may apply. Appendix~\ref{app:wong-au} collects the technical estimates on the figure-eight knot and exponential sums used in the proofs of Sections~\ref{sec:quantum-double-figure8} and~\ref{sec:quantum-trefoil-figure8}.

\smallskip

\smallskip

\noindent {\bf Acknowledgments.} Kalfagianni's research is partially supported by the NSF grants DMS-2603192
 and DMS-2304033 and a travel grant from the Simons Foundation. Marasinghe's research was also partially supported by  NSF grant DMS-2304033.
 Part of this work was completed when all three authors were participating in the IPAM long program ``Quantum Topology, Character Varieties and Low-Dimensional Geometry"
 and supported by IPAM. 
 We thank  Giulio Belletti,  Renaud Detcherry, Yi Liu, Hongbin Sun and  Sunghyuk Park for useful discussions.
 
 An earlier version of this paper considered only the families $M_\phi:=E_{4_1}\cup_\phi E_{4_1}$ and $N_\psi:=E_{4_1}\cup_\psi E_{3_1}$, with the gluing maps $\phi$ and $\psi$ restricted to powers of a Dehn twist. ChatGPT suggested a version of Lemma~6.4 as a first step toward extending our results to arbitrary gluing maps in the family $M_\phi$. This lemma inspired the results of Section~6. We also received assistance from ChatGPT with Lemmas~\ref{lem:top}, \ref{lem:Gcentral}, and \ref{lem:exponential-sums}. We have verified the proofs of these lemmas. We wrote the entire paper ourselves and take sole responsibility for its contents.


\section{Representation volume}\label{part:representation}

\subsection{Basic facts}
Given a closed oriented $3$-manifold $M$ and a representation
$\rho:\pi_1(M)\to\PSL$, one defines its $\PSL$-representation volume, denoted
$\vol_{\PSL}(M,\rho)\in\mathbb R$. We will not need the precise definition in this paper, but will follow the construction and normalizations of
\cite[Section~2.2]{DLW}.  When $M$ is a compact oriented
$3$-manifold with torus boundary and {$\rho:\pi_1(M)\to\PSL$}, the corresponding
volume $\vol_{\PSL}(M,\rho)$ is the volume of the representation of the cusped
manifold $\operatorname{int}(M)$ in the sense of
\cite[Definition~4.12, Theorems~1.1--1.2, and Remark~2.6]{Francaviglia}.

Let $P:\SL\to\PSL$ be the projection identifying each matrix $A$ with $-A$.  For a closed oriented $3$-manifold
$M$ and a representation $\widetilde\rho:\pi_1(M)\to\SL$, define
\[
\vol_{\SL}(M,\widetilde\rho)
:=\vol_{\PSL}(M,P\circ\widetilde\rho).
\]
For $G\in\{\SL,\PSL\}$ set
\[
\cV_G(M):=\{\vol_G(M,\rho):\rho:\pi_1(M)\to G\},
\qquad
\HV_G(M):=\sup\{|v|:v\in\cV_G(M)\}.
\]
Thus
\begin{equation}\label{eq:sl-psl}
\cV_{\SL}(M)\subseteq\cV_{\PSL}(M),
\qquad
\HV_{\SL}(M)\leq\HV_{\PSL}(M).
\end{equation}
For compact $3$-manifolds with torus boundary we use the same abbreviations
$\vol(W,\rho)$ and $\vol_{\SL}(W,\widetilde\rho)$, with the latter again defined
by using the projection $P$. The next theorem summarizes basic results on
representation volume bounds and rigidity that we will use in this paper.
For the  statements on the closed manifolds, see 
\cite[Theorem~1.1, Proposition~1.9, and Lemma~3.6]{DLW}.  For manifolds with
boundary,  Dehn-filling invariance, and the rigidity equivalence, see 
\cite[Theorem~1.3, Proposition~4.17, and Theorem~7.1]{Francaviglia}.

\begin{theorem}\label{thm:basic}
Let $M$ be a closed oriented $3$-manifold and let $W$ be a
compact oriented $3$-manifold with torus boundary.
\begin{enumerate}[label=\textup{(\alph*)}]
\item The sets  $\cV_{\PSL}(M)$ and  $\cV_{\SL}(M)$ are finite, and thus
the volumes
$\HV_{\PSL}(M)$ and $\HV_{\SL}(M)$ are attained.
\item For every $\rho:\pi_1(M)\to\PSL$ and every
$\sigma:\pi_1(W)\to\PSL$, one has
\[
|\vol(M,\rho)|\leq v_3\lVert M\rVert,
\ {\rm and} \
|\vol(W,\sigma)|\leq
v_3\lVert(W,\partial W)\rVert.
\]
\item If $\operatorname{int}(W)$ admits a complete finite-volume hyperbolic
metric, then every $\rho:\pi_1(W)\to\PSL$ satisfies
\begin{equation}\label{eq:volume-rigidity}
|\vol(W,\rho)|\leq
\Vol(W),
\end{equation}
and equality holds if and only if $\rho$ is discrete and faithful.
\end{enumerate}
\end{theorem}

\subsection{Cutting and filling along tori}\label{sec:cutting-filling}
In this section we recall additivity results for representation
volumes of manifolds obtained by gluing two knot complements along
their boundary tori. For a knot $K\subset S^3$, use  the notation $E_K$ from the
Introduction, and denote its meridian--canonical longitude pair by
$(\mu_K,\lambda_K)$. Unoriented isotopy classes of essential simple closed curves on
\(\partial E_K\), called slopes, are in one-to-one correspondence
with elements in  \(\mathbb{Q}\cup\{\infty\}\).
The homology class of a slope $\alpha$  is represented by $p[\mu_K]+q[\lambda_K]$.
For slopes represented by $(p,q)$ and $(p',q')$, their distance is
$\Delta(p/q,p'/q')=|pq'-p'q|$.
Given a slope $\alpha$ on $\partial E_K$, denote by $E_K(\alpha)$
the $3$-manifold obtained from $E_K$ by Dehn filling along $\alpha$,
and let
$
q_\alpha:\pi_1(E_K)\longrightarrow\pi_1(E_K(\alpha))
$
be the homomorphism induced by inclusion. If
$\rho:\pi_1(E_K)\to\PSL$ satisfies $\rho([\alpha])=I$, then there is
a unique representation
\[
\widehat{\rho}:\pi_1(E_K(\alpha))\longrightarrow\PSL
\]
such that
$
\rho=\widehat{\rho}\circ q_\alpha.
$
We call $\widehat{\rho}$ the representation induced by $\rho$.

For two knots $K_1,K_2$, write
$\mu_i:=\mu_{K_i}$ and $\lambda_i:=\lambda_{K_i}$ for $i=1,2$.
Fix an orientation-reversing homeomorphism
$\iota:\partial E_{K_1}\to\partial E_{K_2}$
whose induced map on first homology satisfies
\[
\iota_*([\mu_1])=-[\mu_2],
\qquad
\iota_*([\lambda_1])=[\lambda_2].
\]
For any orientation-reversing homeomorphism
$\psi:\partial E_{K_1}\to\partial E_{K_2}$, set
$M_\psi:=E_{K_1}\cup_\psi E_{K_2}$ and write
$\psi=g\circ\iota$. Then $g$ is orientation preserving and, under the
chosen peripheral bases, is represented by an element of $SL_2(\mathbb Z)$.

\begin{lemma}\label{lem:additivity}
With the preceding notation, denote the inclusions by
$j_i:E_{K_i}\hookrightarrow M_\psi$. If
$\rho:\pi_1(M_\psi)\to\PSL$ and
$\rho_i:=\rho\circ(j_i)_*$, then
\begin{equation}\label{eq:relative-additivity}
\vol(M_\psi,\rho)=\vol(E_{K_1},\rho_1)+\vol(E_{K_2},\rho_2).
\end{equation}
\end{lemma}

\begin{proof}
Let $[\Theta]_{c,b}\in H^3_{c,b}(\PSL;\mathbb R)$ be the continuous bounded
hyperbolic volume class, in the notation of Kim~\cite[Section~2]{Kim}.  Via the
canonical identification of the bounded cohomology of a connected CW-complex
with that of its fundamental group, set
\[
\varphi:=\rho_b^*[\Theta]_{c,b}\in H_b^3(M_\psi;\mathbb R).
\]
Let $T\subset M_\psi$ be the gluing torus.  In the notation of
\cite[Section~6]{BBFIPP}, the inclusions determine maps
\[
\zeta_i^3:H_b^3(M_\psi;\mathbb R)\longrightarrow
H_b^3(E_{K_i},\partial E_{K_i};\mathbb R),\qquad i=1,2.
\]
For each $i$, let
$\iota_{i,b}^*:H_b^3(E_{K_i},\partial E_{K_i};\mathbb R)\longrightarrow
H_b^3(E_{K_i};\mathbb R)$
be induced by the inclusion
$\iota_i:(E_{K_i};\varnothing)\to(E_{K_i},\partial E_{K_i})$.  Since
$\pi_1(\partial E_{K_i})\cong\mathbb Z^2$ is amenable,
$\iota_{i,b}^*$ is an isometric isomorphism by
\cite[Theorem~1.2]{BBFIPP}.  The construction of $\zeta_i^3$ and naturality of
the pullback give
\begin{equation}\label{eq:zeta-restriction}
\zeta_i^3(\varphi)
=\bigl(\iota_{i,b}^*\bigr)^{-1}
  \bigl(\rho_{i,b}^*[\Theta]_{c,b}\bigr).
\end{equation}
Let $c$ denote the comparison map from bounded to ordinary
cohomology, absolute or relative as appropriate. Applying formula
\cite[Lemma~6.1]{BBFIPP} 
to $M_\psi=E_{K_1}\cup_\psi E_{K_2}$ gives
\begin{equation}\label{eq:bounded-evaluation-additivity}
\left\langle c(\varphi),[M_\psi]\right\rangle_{\mathrm{ev}}
=\sum_{i=1}^2
\left\langle c\bigl(\zeta_i^3(\varphi)\bigr),
[E_{K_i}, \partial E_{K_i}]\right\rangle_{\mathrm{ev}},
\end{equation}
where $\langle\cdot,\cdot\rangle_{\mathrm{ev}}$ denotes the natural
pairing between cohomology and homology.
By the closed-manifold definition of representation volume
\cite[Section~2.2]{DLW}, the left-hand side is $\vol(M_\psi,\rho)$.  By
\eqref{eq:zeta-restriction}, the $i$th term on the right is Kim's bounded
cohomology volume $\operatorname{Vol}_2(\rho_i)$
\cite[Definition~2.1]{Kim}.  The interior of a knot exterior is connected,
orientable, aspherical, and tame, and its end has amenable fundamental group.
Kim's equivalence theorem~\cite[Theorem~1.1]{Kim} therefore identifies
$\operatorname{Vol}_2(\rho_i)$ with 
$\vol(E_{K_i},\rho_i)$ used here.  Substitution in
\eqref{eq:bounded-evaluation-additivity} proves
\eqref{eq:relative-additivity}.
\end{proof}

We will also need the following proposition.

\begin{proposition}\label{prop:filling-additivity} 
With the notation and setting of Lemma~\ref{lem:additivity}, suppose that
 $M_\psi$ is irreducible and that the gluing torus
$T\subset M_\psi$ is the unique torus in the canonical toroidal decomposition
of $M_\psi$.
 Let
$\rho\colon \pi_1({M_\psi})\longrightarrow \PSL$ be a representation
and suppose that there is a slope \(\alpha_1\) on \(\partial E_{K_1}\), with
\(\alpha_2=\psi_*(\alpha_1)\), such that
$\rho_i(\alpha_i)=I$, for $i=1,2$.
Then
\[
\vol(M_{\psi},\rho)
=
\vol\bigl(E_{K_1}(\alpha_1),\widehat{\rho}_1\bigr)
+
\vol\bigl(E_{K_2}(\alpha_2),\widehat{\rho}_2\bigr),
\]
where
$\widehat{\rho}_i\colon
\pi_1\bigl(E_{K_i}(\alpha_i)\bigr)\longrightarrow \PSL$
is the representation induced by \(\rho_i\).
If
$\widetilde{\rho}:\pi_1({M_\psi})\longrightarrow\SL$ is a representation such that $\widetilde{\rho}(\alpha_1)=I$, then its
restrictions similarly induce unique representations
$
\widehat{\widetilde{\rho}}_i:
\pi_1\bigl(E_{K_i}(\alpha_i)\bigr)\longrightarrow\SL,
$ and the analogous identity holds for $\vol_{\SL}$.
\end{proposition}

\begin{proof}
By hypothesis, \(T\) is the unique torus in the canonical toroidal decomposition  of \(M_\psi\), and
\(E_{K_1}\) and \(E_{K_2}\) are the two JSJ pieces of \(M_\psi\).
The results follow from  the
additivity principle of~\cite[Theorem~3.5]{DLW}.

For an $\SL$-representation $\widetilde\rho$, apply the $\PSL$ formula to
$P\circ\widetilde{\rho}$. Since
$\widetilde{\rho}_i(\alpha_i)=I$, each restriction factors uniquely
through the Dehn-filling quotient
$
q_{\alpha_i}:\pi_1(E_{K_i})
\longrightarrow\pi_1\bigl(E_{K_i}(\alpha_i)\bigr)
$
as $\widehat{\widetilde{\rho}}_i$. The induced $\PSL$
representations are $P\circ\widehat{\widetilde{\rho}}_i$.
\end{proof}

\begin{remark}\label{different} Note, for any $K_1,K_2\subset S^3$, that the family of 3-manifolds obtained 
by all orientation-reversing gluings of $E_{K_1}$ and $E_{K_2}$
 contains infinitely many pairwise
non-homeomorphic manifolds. Indeed, choose homeomorphisms  $\psi_b$ so that the induced maps on $H_1$ are
\[
(\psi_b)_*(\mu_1)=-\mu_2,
\qquad
(\psi_b)_*(\lambda_1)=b\mu_2+\lambda_2,
\qquad b\ge1.
\]
This map reverses orientation. The Mayer--Vietoris sequence gives
\[
H_1(E_{K_1}\cup_{\psi_b}E_{K_2};\mathbb Z)
\cong \mathbb Z/b\mathbb Z.
\]
Thus distinct positive values of $b$ give nonhomeomorphic
manifolds in each family.
\end{remark}

\section{Gluing two hyperbolic knot complements}
\label{sec:rep-double-figure8}
In this section we show that every closed $3$-manifold obtained by gluing the
exteriors of two hyperbolic knots has maximal representation volume strictly
smaller than the simplicial volume.

Let $K_1,K_2\subset S^3$ be hyperbolic knots, and let $E_i=E_{K_i}$ for
$i=1,2$.

 For any
orientation-reversing homeomorphism
$\psi:\partial E_1\to\partial E_2$, we write
$M_\psi=E_1\cup_\psi E_2$. Let
\[
B_\psi=\begin{pmatrix}a&b\\c&d\end{pmatrix}
\]
be the matrix of $\psi_*$ in the peripheral bases
$(\mu_1,\lambda_1)$ and $(\mu_2,\lambda_2)$. Since $\psi$ reverses
orientation, $\det B_\psi=-1$.

\begin{theorem}\label{thm:rep-double-figure-eight}
For every orientation-reversing homeomorphism
$\psi:\partial E_1\to\partial E_2$,
\begin{equation}\label{eq:double-main}
\HV_{\SL}(M_\psi)
\leq\HV_{\PSL}(M_\psi)
<\Vol(M_\psi).
\end{equation}
\end{theorem}

\begin{proof}
The manifolds $E_1$ and $E_2$ are irreducible, atoroidal hyperbolic
manifolds with incompressible boundary. Hence $M_\psi$ is irreducible, and
its gluing torus is the unique torus in its canonical decomposition. Therefore
$\Vol(M_\psi)
=\Vol(E_1)
+\Vol(E_2)$.

For $i=1,2$, choose meridian-canonical longitude
$(\mu_i,\lambda_i)$ bases of $H_1(\partial E_i;\mathbb Z)$ so that both
the algebraic and geometric intersection numbers of $\mu_i$ with
$\lambda_i$ are $1$. These bases are compatible with the boundary
orientations induced by the chosen orientations on $E_1$ and $E_2$.

For $\rho:\pi_1(M_\psi)\to\PSL$, let $\rho_i$ be its restriction to
$\pi_1(E_i)$. By Lemma \ref{lem:additivity} and~\eqref{eq:volume-rigidity} we have
\begin{equation}\label{eq:double-additivity}
\vol(M_\psi,\rho)
=\vol(E_1,\rho_1)+\vol(E_2,\rho_2), \ {\rm and} \ 
|\vol(M_\psi,\rho)|\leq 
 \Vol(E_1)+\Vol(E_2).
\end{equation}

Suppose, for contradiction, that
$\HV_{\PSL}(M_\psi)=\Vol(M_\psi)$. Since the maximum is attained,
the upper bound in~\eqref{eq:double-additivity} is an equality for some
$\rho$. We have
\[
\begin{aligned}
\operatorname{\Vol}(E_1)+\operatorname{\Vol}(E_2)
&= \left|\operatorname{vol}(M_\psi,\rho)\right| 
= \left|\operatorname{vol}(E_1,\rho_1)
       + \operatorname{vol}(E_2,\rho_2)\right| \\
&\leq \left|\operatorname{vol}(E_1,\rho_1)\right|
     + \left|\operatorname{vol}(E_2,\rho_2)\right| 
\leq \operatorname{\Vol}(E_1)+\operatorname{\Vol}(E_2).
\end{aligned}
\]
Thus equality holds throughout. It follows  there is
$\epsilon\in\{1,-1\}$ such that
\begin{equation}\label{eq:common-sign} 
\vol(E_i,\rho_i)=\epsilon\Vol(E_i), \qquad i=1,2.
\end{equation}

By Theorem~\ref{thm:basic}\((c)\), $\rho_1$ and $\rho_2$ are discrete and faithful and
$|\vol(E_i,\rho_i)|=\Vol(E_i)=\Vol(E_{K_i})$ for $i=1,2$.
After conjugating $\rho$ 
 we can assume that $\rho(\mu_1)$ and $\rho(\lambda_1)$,  $\rho(\mu_2)$ and $\rho(\lambda_2)$ fix the common point  
$\infty\in\partial\mathbb H^3\cong\widehat{\mathbb C}$ .
Choose \(x_1\in\partial E_1\) and
\(x_2=\psi(x_1)\in\partial E_2\), and use their common image
in \(M_\psi\) as the basepoint. The peripheral representations
satisfy
$\rho_1(\gamma)=\rho_2(\psi_*\gamma)$
for every $\gamma\in\pi_1(\partial E_1,x_1)$.
Write $\rho_i(\mu_i)(z) = z + u_i$ and $\rho_i(\lambda_i)(z) = z + v_i$, and set $A_i = \operatorname{Im}(\overline{u_i} v_i)$,
where $u_i,v_i\in {\mathbb C}$. 
Since \(u_i,v_i\) generate a discrete rank-two lattice in
\(\mathbb C\), we have \(A_i\neq0\).

The restriction of $\rho_i$ to the peripheral subgroup
$\pi_1(\partial E_i)=\langle\mu_i,\lambda_i\rangle\cong\mathbb Z^2$ is an
 injective rank-two parabolic representation.
 As specified earlier, on both $E_1$ and $E_2$ we use the
same convention relating the basis $(\mu_i,\lambda_i)$ to the induced
orientation of the cusp torus.
 The oriented Euclidean area of the parallelogram spanned by $u_i$ and $v_i$ is
$A_i:=\operatorname{Im}(\overline{u_i}v_i)\neq0$. 
\smallskip

\noindent\textbf{Claim 1.}
We have \(\operatorname{sgn}(A_1)=\operatorname{sgn}(A_2)\).

\smallskip
\noindent\emph{Proof of Claim 1.}
Consider the geometric holonomy on each $E_i$ with the chosen
peripheral marking.
By Theorem~\ref{thm:basic}\((c)\) and Mostow--Prasad rigidity,
each maximal-volume
representation $\rho_i$ is obtained from the geometric holonomy of
$E_i$, after conjugating in
$\PSL$, by precomposition with an automorphism
induced by a self-homeomorphism of $E_i$, and possibly by applying complex
conjugation.

An orientation-preserving self-homeomorphism preserves both the representation
volume and the oriented cusp area, while an orientation-reversing
self-homeomorphism changes the sign of both.
To compare the signs for the two pieces, for $i=1,2$,  choose the hyperbolic
structure on each \(E_i\) so that its orientation agrees with the
chosen orientation of \(E_i\), and let \(\operatorname{hol}_i\)
be its holonomy. After placing the cusp fixed point at infinity,
the orientation of the cusp torus induced from \(E_i\) has the
same relationship to the standard orientation of \(\mathbb C\)
for \(i=1,2\). Since both peripheral bases are positively oriented,
the corresponding signed cusp areas for
\(\operatorname{hol}_1\) and \(\operatorname{hol}_2\) have the
same sign. Complex conjugation reverses both the signed cusp area
and the representation volume. Consequently, the sign of \(A_i\)
is determined by the sign of \(\operatorname{vol}(E_i,\rho_i)\)
in the same way for \(i=1,2\).
  Hence, by  Equation~\eqref{eq:common-sign} we have 
$\operatorname{sgn}(A_1)=\operatorname{sgn}(A_2)$. $\hfill\diamond$.

\smallskip

\noindent\textbf{Claim 2.}
We have 
$\operatorname{sgn}(A_1)=-\operatorname{sgn}(A_2).$
\smallskip

\noindent\emph{Proof of Claim 2.}
By the definition of \(B_\psi\), we have
\[
\psi_*([\mu_1])=a[\mu_2]+c[\lambda_2],
\qquad
\psi_*([\lambda_1])=b[\mu_2]+d[\lambda_2].
\]
Since the peripheral representations agree through \(\psi_*\),
their translation parameters satisfy
\(u_1=au_2+cv_2\) and \(v_1=bu_2+dv_2\).
Hence we have
\[
\begin{aligned}
A_1
&=\operatorname{Im}(\overline{u_1}v_1)
=\operatorname{Im}
  \left((a\overline{u_2}+c\overline{v_2})(bu_2+dv_2)\right)\\
&=\operatorname{Im}
  \left(ab|u_2|^2+ad\,\overline{u_2}v_2
        +bc\,\overline{v_2}u_2+cd|v_2|^2\right)\\
&=(ad-bc)\operatorname{Im}(\overline{u_2}v_2)
=\det(B_\psi)A_2=-A_2.
\end{aligned}
\]
Here we used
\(\operatorname{Im}(\overline{v_2}u_2)
=-\operatorname{Im}(\overline{u_2}v_2)\)
and \(\det(B_\psi)=-1\). $\hfill\diamond$
\smallskip

Since \(A_2\neq0\), this contradicts
\(\operatorname{sgn}(A_1)=\operatorname{sgn}(A_2)\).
Hence the maximal \(\mathrm{PSL}_2(\mathbb C)\)-representation
volume is strictly less than the simplicial volume.
\end{proof}

\section{Gluing a torus-knot complement to a hyperbolic knot complement}
\label{sec:rep-torus-figure8}
In this  section we prove  that any closed $3$-manifold $M$ obtained by
gluing a nontrivial torus-knot exterior to the exterior of a hyperbolic knot has
$\SL$ and $\PSL$-volume  
 strictly smaller than its simplicial volume.

Let $E_{a,b}$ be the exterior of a nontrivial torus knot $T(a,b)$, and
let $K\subset S^3$ be a hyperbolic knot with exterior $E_K$.

\begin{theorem}\label{thm:torus-figure-eight}
For every orientation-reversing homeomorphism
$\phi:\partial E_{a,b}\to\partial E_{K}$ we have
\begin{equation}\label{eq:torus-figure-eight-main}
\HV_{\SL}(M_\phi)
\leq\HV_{\PSL}(M_\phi)
<\Vol(M_\phi)=\Vol(E_K)
\end{equation}
where $M_{\phi}:=E_{a,b}\cup_\phi E_{K}$.

\end{theorem}

\begin{proof}
Since $E_{a,b}$ , $E_{K}$ are irreducible and have incompressible boundary,  $M_\phi$
is irreducible and the 
gluing torus, say $T$, remains incompressible in it. Furthermore, $M_{\phi} \setminus\setminus T$ has one
Seifert fibered and one  hyperbolic component.

Let $\rho:\pi_1(M_\phi)\to\PSL$, with restrictions $\rho_E$ and
$\rho_{K}$ to the two pieces.
Because $E_{a,b}$ is a Seifert fibered manifold,
$\Vol(E_{a,b})=0$.  Theorem~\ref{thm:basic}\((b)\) and
Lemma~\ref{lem:additivity} imply
\begin{equation}\label{eq:torus-piece-zero}
\vol(M_\phi,\rho)=\vol(E_{K},\rho_{K}),
\qquad
|\vol(M_\phi,\rho)|
\leq \Vol(E_K).
\end{equation}

Assume, for contradiction, that
$\HV_{\PSL}(M_\phi)=\Vol(M_\phi)$.  By
Theorem~\ref{thm:basic}\((a)\), some $\rho$ attains this value in absolute value.
Then equality holds in~\eqref{eq:torus-piece-zero}. 
By Theorem~\ref{thm:basic}\((c)\),
$\rho_{K}$ is discrete and faithful.
Hence, the restriction
$\rho_{K}|_{\pi_1(\partial E_{K})}$ is an injective rank-two parabolic
representation. The regular fiber $h$ of the Seifert fibration of $E_{a,b}$
 generates the center of $\pi_1(E_{a,b})$.  Since the two
peripheral representations agree through $\phi_*$ and the representation on
$\partial E_{K}$ is injective parabolic, $\rho_E(h)$ is a nontrivial
parabolic element. The centralizer of such an  element in  $\PSL$ is abelian.  It follows that $\rho(\pi_1(E_{a,b}))$ is an abelian group.
Hence $\rho_E$ factors through
$H_1(E_{a,b};\mathbb Z)\cong\mathbb Z$, and since $\lambda_{a,b}$ is homologically trivial,
$\rho_E$ sends
$\lambda_{a,b}$ to the identity, contradicting injectivity.
\end{proof}
\vskip 0.09in

\subsection{Zero representation volume gluings}
This section gives a sufficient criterion for all representation volumes of the resulting manifold to be zero and
 it constructs explicit examples with that property.
\begin{lemma}\label{lem:torus-knot-dichotomy}
For every
$\rho:\pi_1(E_{a,b})\to\PSL$, we have
$\rho(h)=I$ or $\rho(\lambda_{a,b})=I$.
\end{lemma}

\begin{proof} Recall the standard presentation
\[
\pi_1(E_{a,b})=\langle x,y\mid x^a=y^b\rangle,
\]
where $h:=x^a=y^b$ represents the regular fiber of the Seifert fibration 
of $E_{a,b}$.

If $\alpha:=\rho(h)=I$, there is nothing to prove.  Suppose
that $\alpha\neq I$.  If $\alpha^2\neq I$ then its centralizer
in $\PSL$ is abelian.  Since $h$ is central, the entire image of $\rho$ lies in
that centralizer and is therefore abelian.  Hence $\rho$ factors through
$H_1(E_{a,b};\mathbb Z)\cong\mathbb Z$ and $\rho(\lambda_{a,b})=I$.

Suppose now that   $\alpha^2= I$.  After
conjugation, its centralizer is $D\rtimes\mathbb Z/2$, where
$D\cong\mathbb C^*$ is a diagonal torus, $\alpha\in D\setminus\{I\}$, and every
element outside $D$ has order two.  Let $u:=\rho(x)$ and $v:=\rho(y)$, so that
$u^a=v^b=\alpha$.  If $u\notin D$, then $u^a=I$ when $a$ is even, whereas
$u^a=u\notin D$ when $a$ is odd.  Either conclusion contradicts
$u^a=\alpha\in D\setminus\{I\}$.  Thus $u\in D$, and the same argument gives
$v\in D$.  The image is again abelian, so $\rho(\lambda_{a,b})=I$.
\end{proof}

\begin{proposition}\label{prop:zero-volume} Let $\phi:\partial E_{a,b}\to\partial E_K$ be an
orientation-reversing homeomorphism, where $K\subset S^3$ is a hyperbolic knot.
Set 
$M:=E_{a,b}\cup_\phi E_{K}$,
$\alpha:=\phi_*(\lambda_{a,b})$
and 
$\beta:=\phi_*(h)$.
Suppose that $E_{K}(\alpha)$ and
$E_{K}(\beta)$ have zero simplicial volume.  Then
$\cV_{\PSL}(M)=\cV_{\SL}(M)=\{0\}$ and
$\Vol(M)=\Vol(E_K)$.
\end{proposition}

\begin{proof}
Both knot
exteriors are irreducible and boundary-incompressible, so $M$ is
irreducible and the gluing torus is incompressible. Moreover,
$E_{a,b}$ is an atoroidal Seifert-fibered manifold, whereas
$E_{K}$ is hyperbolic. Hence the gluing torus is the unique torus in the canonical 
decomposition of  $M$, and $E_{K}$ is its only hyperbolic piece.
Therefore,
$\Vol(M)=\Vol(E_K).$

Let $\rho:\pi_1(M)\to\PSL$, and denote its restrictions to $\pi_1(E_{a,b})$ and $\pi_1(E_{K})$ by
$\rho_E$ and $\rho_{K}$, respectively.  By
Lemma~\ref{lem:torus-knot-dichotomy}, either $\rho_E(h)=I$ or
$\rho_E(\lambda_{a,b})=I$.

Suppose  $\rho_E(h)=I$.
Now Proposition \ref{prop:filling-additivity}  gives
\[
\operatorname{vol}(M,\rho)
=
\operatorname{vol}\bigl(E_{a,b}(h),\widehat\rho_E\bigr)
+
\operatorname{vol}\bigl(E_{K}(\beta),\widehat\rho_{K}\bigr).
\]

Since \(E_{a,b}\) is Seifert fibered and simplicial volume does not
increase under Dehn filling, we have
\[
\|E_{a,b}(h)\|
\leq \|(E_{a,b},\partial E_{a,b})\|=0.
\]
By assumption, \(\|E_{K}(\beta)\|=0\).
Hence Theorem~\ref{thm:basic}\((b)\) implies that both representation
volumes on the right-hand side vanish, and therefore
\(\operatorname{vol}(M,\rho)=0\).

If $\rho_E(\lambda_{a,b})=I$, the same argument gives
\[
\operatorname{vol}(M,\rho)
=
\operatorname{vol}\bigl(E_{a,b}(\lambda_{a,b}),\widehat\rho_E\bigr)
+
\operatorname{vol}\bigl(E_{K}(\alpha),\widehat\rho_{K}\bigr)=0.
\]

Thus every $\PSL$-representation has volume zero.
Since every \(\mathrm{SL}_2(\mathbb C)\)-representation projects to a
\(\mathrm{PSL}_2(\mathbb C)\)-representation and its volume is defined
to be the volume of that projection, we also have
$ {\mathcal V}_{\mathrm{SL}_2(\mathbb C)}(M)=\{0\}$.
\end{proof}

We now specialize Proposition~\ref{prop:zero-volume} to the figure-eight knot.
{The slopes $\gamma$ for which
$\lVert E_{4_1}(\gamma)\rVert=0$ are ${\mathcal S}_{4_1}:=\{\infty,-4,-3,-2,-1,0,1,2,3,4\}$.} It is known that
$E_{4_1}(\infty)=S^3$, the fillings at $\pm1,\pm2,\pm3$ are small Seifert
manifolds, $E_{4_1}(0)$ is a torus bundle and $E_{4_1}(\pm4)$ are graph
manifolds.  Every other filling is hyperbolic.  See \cite[Theorem~1.1(4)]{BrittenhamWu} for the Seifert fibered fillings and \cite{Teragaito} for the 
description of the toroidal fillings.
In a meridian--longitude basis $(\mu_{a,b}, \lambda_{a,b})$
on $\partial E_{a,b}$, the regular fiber of the Seifert fibration  is
\begin{equation}\label{eq:fiber-slope}
[h]=ab[\mu_{a,b}]+[\lambda_{a,b}]
\end{equation}
up to  sign.  Since a torus homeomorphism preserves slope distances,
$\Delta(\alpha,\beta)
=\Delta(\lambda_{a,b},h)=|ab|$.
The largest distance between two slopes in $\mathcal S_{4_1}$ is $8$, attained
by $-4$ and $4$; the meridional slope has distance $1$ from every integral
slope.
Thus Proposition~\ref{prop:zero-volume} can apply only if
$|ab|\leq8$.  Since $|a|,|b|>1$ are coprime, this forces
$\{|a|,|b|\}=\{2,3\}$. 
Let $E_{3_1}$ be the right-handed trefoil exterior and orient its peripheral basis so
that
$[h]=6[\mu_{3_1}]+[\lambda_{3_1}]$.
For $p\in\mathbb Z$ define 
{$\varphi_p:\partial E_{3_1}\to\partial E_{4_1}$} so that on the first homology we have
\begin{equation}\label{eq:explicit-gluing}
(\varphi_p)_*([\mu_{3_1}])=-[\mu_{4_1}],
\qquad
(\varphi_p)_*([\lambda_{3_1}])=p[\mu_{4_1}]+[\lambda_{4_1}].
\end{equation}

\begin{equation}\label{eq:fiber-image}(\varphi_p)_*(h)=(p-6)[\mu_{4_1}]+[\lambda_{4_1}].
\end{equation}

\begin{corollary}\label{cor:explicit-zero}
For $p=2,3,4$, the manifold {$M_{\varphi_p}$} satisfies
{$\cV_{\PSL}(M_{\varphi_p})=\cV_{\SL}(M_{\varphi_p})=\{0\}$} and
{$\Vol(M_{\varphi_p})=2v_3$}.
The two figure-eight filling slopes in the three cases are, respectively,
$(p,p-6)=(2,-4),(3,-3), (4,-2)$.
\end{corollary}

\begin{proof}
Equations~\eqref{eq:explicit-gluing}--\eqref{eq:fiber-image} identify the
images of {$\lambda_{3_1}$} and $h$ with the slopes $p$ and $p-6$.  Both belong to
$\mathcal S_{4_1}$, so Proposition~\ref{prop:zero-volume} applies.
\end{proof}


\section{$SO(3)$-TQFT preliminaries}\label{part:quantum}
In this section we recall some properties of the $SO(3)$-Reshetikhin--Turaev 
TQFT that we need in this paper. {These properties were established
in \cite{ReTu}.}
Here we will follow the skein-theoretic  construction  given in \cite{BHMV1995}.
The anomaly of the TQFT is a root of unity. In the discussion below we  retain it as an explicit
unit-modulus factor; it does not affect the absolute-value asymptotics  in the main results of the paper.
See \cite{DKGromov} for related discussion.
For odd $r\ge3$, let
$A_r=e^{\pi i/r}$, $q=A_r^2=e^{2\pi i/r}$, and
$t=A_r^4=q^2=e^{4\pi i/r}$. Also let
\[
 [n]=\frac{q^n-q^{-n}}{q-q^{-1}}
 =\frac{\sin(2\pi n/r)}{\sin(2\pi/r)},
 \qquad
 \eta_r=\frac{2\sin(2\pi/r)}{\sqrt r}.
\]
\begin{enumerate} [label=\textup{(\alph*)}]
\item For a closed oriented $3$-manifold $M$, the theory of  \cite{ReTu, BHMV1995}
gives the  Reshetikhin--Turaev invariant $\RT_r(M;q)\in {\mathbb C}$.
The  Turaev--Viro
invariants of $M$, denoted by  $\TV_r(M;q)$, are obtained from this theory via  the relation of \cite{Roberts1995}

\begin{equation}\label{eq:tv-rt-roberts}
 \TV_r(M;q)=\RT_r(M;q)\overline{\RT_r(M;q)}
 =|\RT_r(M;q)|^2.
\end{equation}

\item To every closed oriented surface $\Sigma$,  the theory  assigns a finite-dimensional complex vector space
$\RT_r(\Sigma)$ with a natural nondegenerate Hermitian pairing
$\langle\cdot,\cdot\rangle$. We do
not assume that this pairing is positive definite for an arbitrary surface at
the root used here.
\item As in \cite[Section~2.4]{Detcherry2021}, let $X_i(z)$ be the $i$-th
Chebyshev polynomial in the skein variable $z$, defined recursively by
\[
X_1(z)=1,\qquad X_2(z)=z,\qquad
X_{i+1}(z)=zX_i(z)-X_{i-1}(z)\quad(i\ge2),
\]
and let
$f_i\in\RT_r(T^2)$ be represented by the solid torus whose core is colored
by $X_i(z)$, and set
$ e_i=(-1)^{m-1}f_i$, $1\le i\le m:=\frac{r-1}{2}$.
The vectors $e_1,\ldots,e_m$ are an orthonormal basis of the
positive-definite Hermitian space $\RT_r(T^2)$ and we have
\[
\left\langle
\sum_{i=1}^{m} a_i e_i,\,
\sum_{i=1}^{m} b_i e_i
\right\rangle
=
\sum_{i=1}^{m}\overline{a_i}\,b_i.
\]
We note that our convention for the Hermitian pairing on $\RT_r(T^2)$ here is not identical to the pairing  $\langle , \rangle_{\mathrm{BHMV}}$ of \cite{BHMV1995}. More specifically we have
\(
\langle v,w\rangle
:= \langle w,v\rangle_{\mathrm{BHMV}}.
\)

\item If $M$ is a compact oriented $3$-manifold with $\partial M=\Sigma$,
it assigns a vector
$\RT_r(M)\in\RT_r(\Sigma)$. If $M$ is closed, this agrees with the invariant
$\RT_r(M;q)$ defined above.
\end{enumerate}

 The orientation-preserving mapping
class group of the torus is
$\operatorname{Mod}^+(T^2)\cong SL_2(\mathbb Z)$
whereas the full mapping class group, including orientation reversing homeomorphisms, is
$GL_2(\mathbb Z)$.
Let $\omega$ be the algebraic-intersection form on
$H_1(T^2;\mathbb Q)$ and  choose a meridian--longitude basis with
$\omega(\mu,\lambda)=1$.
A Lagrangian of $H_1(T^2;\mathbb Q)$ is of the form $L=\mathbb Q\langle x\rangle$, where 
$0\neq x\in H_1(T^2;\mathbb Q)$. Given Lagrangians $L_j=\mathbb Q\langle x_j\rangle$, $j=1,2,3$,
the Maslov index $\mu(L_1,L_2,L_3)$ is zero if
two of the Lagrangians coincide (i.e. whenever
two of the spanning vectors are linearly dependent).
 Otherwise, writing
$x_3=\alpha x_1+\beta x_2$, $\mu(L_1,L_2,L_3)=
\operatorname{sign}(\alpha\beta\omega(x_1,x_2))$.
Fix the Lagrangian
$L=\mathbb Q\langle\mu\rangle$.
The extended mapping class group of the torus $T^2$  is $\operatorname{Mod}^+(T^2) \times \mathbb Z$, 
with multiplication
\[
 (f,n)(g,k)=
 \bigl(fg,n+k+\mu(L,f(L),fg(L))\bigr).
\]
The projection $(f,n)\mapsto f$ gives a central extension
\[
 1\longrightarrow\mathbb Z\longrightarrow
 \widetilde{\operatorname{Mod}}(T^2)
 \longrightarrow\operatorname{Mod}^+(T^2)\longrightarrow1.
\]
Let $\mathfrak z:=(\operatorname{id},1)$ denote the positive generator of the kernel. Thus
$\mathfrak z^n=(\operatorname{id},n)$ and set 
\[
 S=\begin{pmatrix}0&-1\\1&0\end{pmatrix},\qquad
 T=\begin{pmatrix}1&1\\0&1\end{pmatrix},\qquad
 \widetilde S=(S,0),\qquad \widetilde T=(T,0).
\]
We have
$\operatorname{Mod}^+(T^2)\cong SL_2(\mathbb Z)$ and

\[
 \widetilde{\operatorname{Mod}}(T^2):=
 \left\langle\widetilde S,\widetilde T,\mathfrak z\ \middle|\
 \mathfrak z\text{ central},\ \widetilde S^4=1,\
 (\widetilde S\widetilde T)^3=\mathfrak z^{-1}\widetilde S^2
 \right\rangle .
\]
Changing the Maslov sign convention replaces $\mathfrak z$ by
$\mathfrak z^{-1}$. Any two lifts of the same mapping class differ by a power
of $\mathfrak z$.

\begin{proposition}\label{prop:extended-torus-representation}
We have
\begin{align}
& \rho_r(\widetilde T^p)e_i=\theta_i^p e_i,
\qquad \theta_i=(-A_r)^{i^2-1}=(-1)^{i-1}q^{(i^2-1)/2},
 \label{eq:general-twist-action}\\
& \rho_r(\widetilde S)e_i=\frac{2}{\sqrt r}\sum_{j=1}^m
 (-1)^{i+j}\sin\!\left(\frac{2\pi ij}{r}\right)e_j, \qquad
 \rho_r(\mathfrak z)=\kappa_r\operatorname{id},\quad |\kappa_r|=1.
 \label{eq:general-S-action}
\end{align}
The operators $\rho_r(\widetilde S)$ and $\rho_r(\widetilde T)$ are unitary.
\end{proposition}

\begin{proof}
The generator formulas in the $f_i$-basis and the extended-group relations
are given in \cite[Section~2.4]{Detcherry2021}. Passing to
$e_i=(-1)^{m-1}f_i$ gives \eqref{eq:general-twist-action} and
\eqref{eq:general-S-action}. Since $|\theta_i|=1$,
$\rho_r(\widetilde T)$ is unitary, while
$\frac4r\sum_{j=1}^m
 \sin\!\left(\frac{2\pi ij}{r}\right)
 \sin\!\left(\frac{2\pi kj}{r}\right)=\delta_{ik}$
shows directly that $\rho_r(\widetilde S)$ is unitary.
\end{proof}


For a zero-framed knot $K\subset S^3$,
in the skein convention of
\cite[Proposition 3.1]{Detcherry2021}, the evaluation of \(K\)
colored by \(X_n\) is
\[
\langle K,X_n\rangle
=
(-1)^{n-1}[n]J_n'(K;t),
\qquad t=A_r^4=q^2,
\]
where \(J_n'(\bigcirc;t)=1\). Since
\(e_n=(-1)^{m-1}f_n\), the corresponding coefficient in the
\(e_n\)-basis is
\[
(-1)^{m-1}(-1)^{n-1}[n]J_n'(K;t)
=
(-1)^{m-n}[n]J_n'(K;t).
\]
We set
\begin{equation}\label{eq:general-knot-state}
\mathbf J_r(K):=\sum_{n=1}^m(-1)^{m-n}[n]J_n'(K;t)e_n.
\end{equation}

\begin{proposition}\label{prop:quantum-gluing} Let $M_\psi:=E_{K_1}\cup_\psi E_{K_2}$  be a closed 3-manifold  obtained by identifying 
 knot exteriors $E_{K_1}, E_{K_2}\subset S^3$ by  orientation-reversing homeomorphism  
$\psi:\partial E_{K_1}\to\partial E_{K_2}$. Write $\psi=g\circ\iota$.
Then,
for any lift $\widetilde g$ to the extended torus mapping
class group,
\[
\left|\operatorname{RT}_r(M_\psi;q)\right|
=
\eta_r^2
\left|
\left\langle
\mathbf J_r(K_2),
\rho_r(\widetilde g)\overline{\mathbf J_r(K_1)}
\right\rangle
\right|.
\]
Here, the bar denotes coefficientwise complex
conjugation in the basis $e_1,\ldots,e_m$.
If $K_1$ is amphicheiral, then
$\overline{\mathbf J_r(K_1)}=\mathbf J_r(K_1)$.

\end{proposition}

\begin{proof}
Let $K_1^*$ denote the mirror of $K_1$. Reflection gives an
orientation-preserving homeomorphism
$E_{K_1}\to -E_{K_1^*}$ whose peripheral matrix is
$R=\operatorname{diag}(-1,1)$. Since $\psi_*=gR$, it follows that
$M_\psi\cong (-E_{K_1^*})\cup_g E_{K_2}$.
The Hermitian gluing axiom of
\cite[\S1.A, axiom~(Q2), p.~885]{BHMV1995}, together with
functoriality under mapping cylinders
\cite[\S1.A, p.~886]{BHMV1995}, therefore gives
\[
\left|\operatorname{RT}_r(M_\psi;q)\right|
=
\left|
\left\langle
\rho_r(\widetilde g)\RT_r(E_{K_1^*}), \RT_r(E_{K_2})
\right\rangle
\right|.
\]
Here we use our convention that the pairing is conjugate-linear
in its first argument and the   anomaly factors disappear upon
taking absolute values
\cite[\S1.8, p.~890]{BHMV1995}.

Proposition~3.1 of~\cite{Detcherry2021}, expressed in the basis
$e_i=(-1)^{m-1}f_i$, gives
\[
\operatorname{RT}_r(E_K)
=\eta_r\sum_{i=1}^{m}(-1)^{m-i}[i]J_i'(K;t)e_i
=\eta_r\mathbf J_r(K),
\]
 while the mirror identity
$J_n'(K^*;t)=\overline{J_n'(K;t)}$ implies
$\mathbf J_r(K^*)=\overline{\mathbf J_r(K)}$.
Substituting these identities and applying Hermitian symmetry
proves the formula. If $K_1$ is amphicheiral, then
$\mathbf J_r(K_1^*)=\mathbf J_r(K_1)$. This proves the desired result.\end{proof}
\smallskip


\section{A gluing criterion for the volume conjecture}\label{embedding}
In this section we give conditions under which, if two knot
complements $E_{K_1}$ and $E_{K_2}$ satisfy the Turaev--Viro  invariants volume
conjecture, then so does every $3$-manifold
$E_{K_1}\cup_\psi E_{K_2}$ obtained by gluing  them along their  boundary tori
by an orientation-reversing homeomorphism $\psi$.
The first step to obtaining this criterion is  realizing the torus TQFT spaces $\RT_r(T^2)$
as finite-dimensional
subspaces of 
an $L^2$-space using step functions on  $[0,\infty)$.
This idea has appeared before 
in~\cite{FreedmanKrushkal2006}, where the authors work with the $SU(2)$-Reshetikhin--Turaev TQFT  at the root of unity $A=e^{\pi i/(2r)}$ while here
we need to adapt it in the $SO(3)$ setting at the root $A=e^{\pi i/(r)}$.

Let $L^2(\mathbb R_{\geq 0}):=L^2([0,\infty),dx)$ denote the Hilbert  space of measurable functions
$f:[0,\infty)\to\mathbb C$ where \[
\int_0^\infty |f(x)|^2\,dx<\infty,
\]
where $dx$ is Lebesgue measure, and two functions that agree everywhere on $[0,\infty)$, except on a set of measure zero, are identified.
This space is equipped with the inner product
\[
 \langle f,h\rangle:=\int_0^\infty \overline{f(x)}h(x)\,dx,
 \qquad \|f\|_2=(\langle f,f\rangle)^{1/2}=\left(\int_0^\infty |f(x)|^2\,dx\right)^{1/2}.\]

For $0\le s\le m-1$, consider the interval
$ I_{r,s}=\left[\frac{s}{\sqrt r},
                   \frac{s+1}{\sqrt r}\right) \subset [0, \infty)$, and   the  step function defined by 
 $b_{r,s}:=r^{1/4}$ on
 $I_{r,s}$ and zero outside $I_{r,s}$. For every $r$, the  functions
  $b_{r,s}$ are orthonormal in the above Hilbert space.  Consider the subspace $\mathcal P_r:=\operatorname{span}\{b_{r,0},\ldots,b_{r,m-1}\}$ of $L^2(\mathbb R_{\geq 0})$.
It consists of step functions that are constant
on each interval $I_{r,s}$, $0\le s\le m-1$, and vanish outside
$[0,m/\sqrt r)$.
 Since
$e_1,\ldots,e_m$ are an orthonormal basis of $\operatorname{RT}_r(T^2)$,
the map
\[
 \mathcal U_r:\operatorname{RT}_r(T^2)\longrightarrow L^2(\mathbb R_{\geq 0}),
 \qquad \mathcal U_r(e_{m-s})=b_{r,s},\qquad 0\le s\le m-1,
\]
is an isometric embedding whose image is
the subspace $\mathcal P_r$.

For a knot $K$, let ${\bf J}_r(K)$ be the state  of the complement of $K$ from \eqref{eq:general-knot-state},
and let $J_i(K;t)=[i]J_i'(K;t)$ be the unreduced colored Jones
polynomial. 
The image of   the knot state ${\bf J}_r(K)$ under the above embedding 
$\mathcal U_r(\mathbf J_r(K))$ has value
$r^{1/4}(-1)^sJ_{m-s}(K;t)$ on $I_{r,s}$ and is zero outside the union
of these intervals. Assume that $J_m(K;t)\neq 0$. Then, the image of
the normalized knot state 
$F_{r,K}:=r^{-1/4}{\bf J_r}(K)/J_m(K;t)$, is
\begin{equation} \label{stateim}
\mathcal U_r(F_{r,K})(x)
=
(-1)^s\frac{J_{m-s}(K;t)}{J_m(K;t)}
\quad (x\in I_{r,s}),
\qquad
\mathcal U_r(F_{r,K})(x)=0\quad (x\geq m/\sqrt r).
\end{equation}

It is convenient  for us to identify  $\operatorname{RT}_r(T^2)$ with $\mathcal P_r$ via
$\mathcal U_r$.  In particular, $e_{m-s}$ is identified with the step-function
that is $r^{1/4}$ on $I_{r,s}$ and zero elsewhere.
We also use $\rho_r(\widetilde g)$ to denote its transported operator
$\mathcal U_r\rho_r(\widetilde g)\mathcal U_r^{-1}$ on $\mathcal P_r$.
Abusing our  notation, we use the same symbol for a
vector in $\operatorname{RT}_r(T^2)$ and for its image under
$\mathcal U_r$. For instance we use $F_{r,K}$ also for the image
$\mathcal U_r(F_{r,K})$.

Because $\mathcal U_r$ is an isometry, the pairing of any two states
and the pairing of their images agree. In particular, given  knots $K_1$ and
$K_2$, with $J_m(K_1;t),J_m(K_2;t)\neq 0$,
and normalized states $F_{r, K_1}$, $F_{r,K_2}$ respectively, then
we have

\[
\begin{aligned}
\frac{
\left\langle
\mathbf J_r(K_1),\rho_r(\widetilde g)\mathbf J_r(K_2)
\right\rangle_{\operatorname{RT}_r(T^2)}}
{
\sqrt r\,\overline{J_m(K_1;t)}\,J_m(K_2;t)
}
 &=
\left\langle
F_{r,K_1},
\rho_r(\widetilde g)F_{r,K_2}
\right\rangle_{\operatorname{RT}_r(T^2)}\\
&=
{\int_0^\infty
\overline{F_{r,K_1}(x)}
\bigl(\rho_r(\widetilde g)F_{r,K_2}\bigr)(x)\,dx.}
\end{aligned}
\]

\begin{remark}The complex conjugate in the denominator arises
because the pairing on $\RT_r(T^2)$ is conjugate-linear in its first variable.
\end{remark}

\begin{definition}
Let  $z\in\mathbb C$ with $\operatorname{Re}z\ge0$. For any $x\in[0,\infty)$, define
$G_z(x):=e^{-\pi z x^2}$. 

Note that if  $\operatorname{Re}z>0$, then $G_z\in L^2(\mathbb R_{\geq 0})$.
\end{definition}

\vskip 0.1in

\begin{theorem}\label{thm:gluing-criterion}
Let $K_1,K_2\subset S^3$ be nontrivial knots, and suppose that, for all sufficiently large $r=2m+1$,
$J_m(K_1;e^{4\pi i/r}), J_m(K_2;e^{4\pi i/r})\ne0$.
Assume that the following hold:
\begin{enumerate}
\item[(a)] We have
\begin{equation}\label{eq:criterion-top-growth}
 \lim_{\substack{r\to\infty\\ r\ \mathrm{odd}}}\frac1r\log|J_m(K_j;t)|
 =\frac{\Vol(E_{K_j})}{4\pi},
 \ \ {\rm for} \ \  j=1,2.
\end{equation}
\item[(b)] There is $z_1\in\mathbb C$, with
$\operatorname{Re}z_1>0$, such that
\[
 \|F_{r,K_1}-G_{z_1}\|_2=o(r^{-1/4}).
\]
\item[(c)] There is \(z_2 \in \mathbb{C}\), with \(\operatorname{Re} z_2 \ge 0\),
such that \(F_{r,K_2}\) converges pointwise to \(G_{z_2}\). Moreover,
there is a constant \(C>0\), independent of \(r\) and \(x\), such that
$ |F_{r,K_2}(x)| \le C,$
for all sufficiently large odd \(r\) and all \(x \in \mathbb{R}_{\ge 0}\).
\end{enumerate}
Then, for every orientation-reversing homeomorphism
$\psi:\partial E_{K_1}\longrightarrow \partial E_{K_2},$
we have
\[
\lim_{\substack{r\to\infty\\ r\ {\rm odd}}}
\frac{2\pi}{r}\log \operatorname{TV}_r(M_\psi;q)
=
\operatorname{Vol}(E_{K_1})+\operatorname{Vol}(E_{K_2})
=
\operatorname{Vol}(M_\psi).
\]
\end{theorem}

\smallskip

Before proving Theorem~\ref{thm:gluing-criterion}, we need two
quantitative estimates for the quantum action on Gaussian states.
Using the embedding above, we regard the quantum operators
$\rho_r(\widetilde S)$ and $\rho_r(\widetilde T)$ as linear maps
on $\mathcal P_r\subset L^2(\mathbb R_{\geq 0})$.

Let $C_c(\mathbb R_{\geq 0})$ denote the space of continuous functions on $[0,\infty)$ with compact support. For $a\in\mathbb Z$, define $\mathcal T^a$ on $L^2(\mathbb R_{\geq 0})$ and
$\mathcal S$ initially on $C_c(\mathbb R_{\geq 0})$ by
\begin{equation}\label{eq:limit-T-definition}
 (\mathcal T^af)(x):=e^{\pi iax^2}f(x),
 \qquad
 (\mathcal Sf)(x):=2\int_0^\infty\cos(2\pi xy)f(y)\,dy.
\end{equation}
So $(\mathcal Sf)$ is the Fourier cosine transform of $f$. The operator $\mathcal S$ extends uniquely to a unitary involution on
$L^2(\mathbb R_{\geq 0})$; see
\cite[Chapter~5, Theorems~1.9 and~1.12]{SteinShakarchi}.

For $\operatorname{Re}z>0$, we take $z^{1/2}$ to be the unique square
root of $z$ with positive real part, and set $z^{-1/2}:=1/z^{1/2}$.

Next we introduce a family of  step functions $G_{z,r}$ that approximate the Gaussian $G_z$ in $L^2(\mathbb R_{\geq 0})$ and they interact particularly well with the quantum 
$\mathcal T^a$ and $\mathcal S$. Since every mapping class $g\in\operatorname{SL}_2(\mathbb Z)$ can be written as a word in $S$ and $T$, this allows us to analyze the action of $\rho_r(\widetilde g)$ on vectors $f_r\in\mathcal P_r$ that are close in $L^2$ to a Gaussian $G_z$.

For such $z$, define $G_{z,r}\in\mathcal P_r$ by
\[
G_{z,r}(x)
:=G_z\!\left(\frac{s+\frac12}{\sqrt r}\right)
=e^{-\pi z(s+\frac12)^2/r},
\qquad x\in I_{r,s},\quad 0\le s\le m-1,
\]
and set $G_{z,r}=0$ outside $[0,m/\sqrt r)$.

\begin{lemma}\label{lem:gaussian-generators}
For every $a\in\mathbb Z$ and every $z\in\mathbb C$ with
$\operatorname{Re}z>0$, we have
\begin{equation}\label{eq:sampled-T}
\theta_m^{-a}\rho_r(\widetilde T^a)G_{z,r}
=e^{-\pi ia/(4r)}G_{z-ia,r}.
\end{equation}
Moreover, there exists $c_z>0$ such that
\begin{equation}\label{eq:sampled-S}
\left\|
(-1)^{(r+1)/2}\rho_r(\widetilde S)G_{z,r}
-z^{-1/2}G_{1/z,r}
\right\|_2
=O_z(e^{-c_zr}),
\end{equation}
and
\begin{equation}\label{eq:sampled-gaussian-L2}
\|G_{z,r}-G_z\|_2=O_z(r^{-1/2}).
\end{equation}
Finally, we have
\begin{equation}\label{eq:gaussian-generator-actions}
\mathcal T^aG_z=G_{z-ia},
\qquad
\mathcal SG_z=z^{-1/2}G_{1/z}.
\end{equation}
\end{lemma}
\begin{proof}
Identity \eqref{eq:sampled-T} follows directly from
\eqref{eq:general-twist-action}.

Let us now prove \eqref{eq:sampled-S}. 
Since $r=2m+1$, for  $i=m-s$ and $j=m-t$, Equation
\eqref{eq:general-S-action} gives
\[
(-1)^{i+j}\sin\!\left(\frac{2\pi ij}{r}\right)
=
(-1)^{(r+1)/2}
\cos\!\left(
\frac{2\pi(s+\frac12)(t+\frac12)}{r}
\right).
\]
Therefore, for $0\le s\le m-1$ and $x\in I_{r,s}$,
\[
\bigl((-1)^{(r+1)/2}\rho_r(\widetilde S)G_{z,r}\bigr)(x)
=
\frac{2}{\sqrt r}\sum_{t=0}^{m-1}
\cos\!\left(
\frac{2\pi(s+\frac12)(t+\frac12)}{r}
\right)
e^{-\pi z(t+\frac12)^2/r}.
\]

Using $2\cos\theta=e^{i\theta}+e^{-i\theta}$, the sum above equals
\[
\frac{1}{\sqrt r}\sum_{t=-m}^{m-1}
e^{-\pi z(t+\frac12)^2/r}
e^{2\pi i(s+\frac12)(t+\frac12)/r}.
\]

We extend the sum to all $t\in\mathbb Z$ by adding the terms
$t\ge m$ and $t\le -m-1$. Since $r=2m+1$, for these terms we have
$\left|t+\frac12\right|=\frac r2+j$, $j=0,1,\ldots$.
Since
$\left|
e^{2\pi i(s+\frac12)(t+\frac12)/r}
\right|=1$, 
each  added term satisfies
\[
e^{-\pi\operatorname{Re}(z)(t+\frac12)^2/r}
\le
e^{-\pi\operatorname{Re}(z)(r/2+j)^2/r}.
\]
Now since 
$\frac{(r/2+j)^2}{r}
=
\frac r4+j+\frac{j^2}{r}
\ge
\frac r4+j$,
we obtain
\[
\left|
e^{-\pi z(t+\frac12)^2/r}
e^{2\pi i(s+\frac12)(t+\frac12)/r}
\right|
\le
e^{-\pi\operatorname{Re}(z)r/4}
e^{-\pi\operatorname{Re}(z)j}.
\]
Finally, since $\operatorname{Re}z>0$, summing the resulting geometric
series for $t\in (-\infty, -m-1]\cup [m, \infty)$ we see that there is  $c_z>0$ so that we have
\[
\frac1{\sqrt r}
\sum_{\substack{t\ge m\\ \text{or }t\le -m-1}}
\left|
e^{-\pi z(t+\frac12)^2/r}
e^{2\pi i(s+\frac12)(t+\frac12)/r}
\right|
=
O_z(e^{-c_zr}),
\]
 uniformly in $s$.
Applying Poisson summation
\cite[Chapter~5, Theorem~3.1]{SteinShakarchi}, and using the formula
\[
\int_{-\infty}^{\infty} e^{-ax^2+bx}\,dx
=
\sqrt{\frac{\pi}{a}}\,
e^{\,b^2/(4a)},
\]
which holds  for any \(a,b\in\mathbb C\) with \(\operatorname{Re}(a)>0\), we obtain
\[
\frac{1}{\sqrt r}\sum_{t\in\mathbb Z}
e^{-\pi z(t+\frac12)^2/r}
e^{2\pi i(s+\frac12)(t+\frac12)/r}
=
z^{-1/2}\sum_{k\in\mathbb Z}(-1)^k
e^{-\pi(s+\frac12-kr)^2/(rz)}.
\]

By the definition of $G_{1/z,r}$, for $x\in I_{r,s}$ we have
$G_{1/z,r}(x)
=e^{-\pi(s+\frac12)^2/(rz)}$ and hence
the $k=0$ term is exactly
$z^{-1/2}G_{1/z,r}(x)$.

We now estimate the remaining terms. Since
$0<s+\tfrac12<r/2$, for $k\ne0$ the reverse triangle
inequality gives
$\left|s+\frac12-kr\right|
\ge
\left(|k|-\frac12\right)r$.
Moreover, we have
$\operatorname{Re}(1/z)=\frac{\operatorname{Re}z}{|z|^2}>0$, and hence we obtain
\[
\left|
e^{-\pi(s+\frac12-kr)^2/(rz)}
\right|
\le
e^{-\pi\operatorname{Re}(1/z)(|k|-\frac12)^2r}.
\]
Since for $ k\ne0$ we have
$\left(|k|-\frac12\right)^2
\ge
\frac14+(|k|-1),$
we obtain that there is $c_z>0$, such that we have
$$
\sum_{k\ne0}
\left|
e^{-\pi(s+\frac12-kr)^2/(rz)}
\right|
\le
2e^{-\pi\operatorname{Re}(1/z)r/4}
\sum_{j=0}^{\infty}
e^{-\pi\operatorname{Re}(1/z)jr} \\
=
O_z(e^{-c_zr}),$$
uniformly in $s$.
Combining this estimate with the error from extending the original
finite sum to all $t\in\mathbb Z$, we obtain, uniformly for
$0\le s\le m-1$ and $x\in I_{r,s}$,
\[
\left|
(-1)^{(r+1)/2}\rho_r(\widetilde S)G_{z,r}(x)
-
z^{-1/2}G_{1/z,r}(x)
\right|
=
O_z(e^{-c_zr}).
\]
Both $\rho_r(\widetilde S)G_{z,r}$ and $G_{1/z,r}$ belong to
$\mathcal P_r$, and hence vanish outside $[0,m/\sqrt r)$. Therefore,
using the preceding uniform pointwise estimate, and since $m=(r-1)/2$,
\[
\left\|
(-1)^{(r+1)/2}\rho_r(\widetilde S)G_{z,r}
-z^{-1/2}G_{1/z,r}
\right\|_2^2
\le
\frac{m}{\sqrt r}\,O_z(e^{-2c_zr})
=
O_z\!\left(\sqrt r\,e^{-2c_zr}\right).
\
\]
Taking square roots
and decreasing $c_z>0$ if necessary we obtain \eqref{eq:sampled-S}.

Finally, note that
$G_z'(x)=-2\pi z xG_z(x)\in L^2(\mathbb R_{\geq 0})$.
For $0\le s\le m-1$, let
$x_{r,s}:=\frac{s+\frac12}{\sqrt r}$
be the midpoint of $I_{r,s}$.
Since $G_{z,r}(x)=G_z(x_{r,s})$ and
$|x-x_{r,s}|\le \frac{1}{2\sqrt r}$, the Cauchy--Schwarz
inequality gives
\[
|G_{z,r}(x)-G_z(x)|^2
=
\left|\int_x^{x_{r,s}}G_z'(u)\,du\right|^2
\le
\frac{1}{2\sqrt r}
\int_{I_{r,s}}|G_z'(u)|^2\,du.
\]
Integrating over $I_{r,s}$, and noting that this interval has  length $r^{-1/2}$, we obtain
\[
\int_{I_{r,s}}|G_{z,r}(x)-G_z(x)|^2\,dx
\le
\frac{1}{2r}
\int_{I_{r,s}}|G_z'(u)|^2\,du.
\]
Summing over $0\le s\le m-1$ and using $G_z'\in L^2(\mathbb R_{\geq 0})$ gives
$\int_0^{m/\sqrt r}|G_{z,r}(x)-G_z(x)|^2\,dx
=O_z(r^{-1})$.
Since $\operatorname{Re}z>0$, we can find some $c_z>0$, so that the Gaussian tail satisfies
$\int_{m/\sqrt r}^{\infty}|G_z(x)|^2\,dx=O_z(e^{-c_zr})$.
Therefore
$\|G_{z,r}-G_z\|_2^2=O_z(r^{-1})$ 
which proves \eqref{eq:sampled-gaussian-L2}.

The identities in \eqref{eq:gaussian-generator-actions} follow from
the definition of $\mathcal T^a$ and the Gaussian integral
\[
2\int_0^\infty e^{-\pi zy^2}\cos(2\pi xy)\,dy=\int_{-\infty}^{\infty} e^{-\pi z y^2+2\pi ixy}\,dy
=z^{-1/2}e^{-\pi x^2/z}.
\]
\end{proof}

\medskip

We fix a word
$g=T^{a_0}ST^{a_1}S\cdots ST^{a_\ell}$
in $\operatorname{Mod}^+(T^2)$, where $\ell\ge0$ and
$a_i\in\mathbb Z$.  We  choose a lift
$\widetilde g\in\widetilde{\operatorname{Mod}}(T^2)$, and we set
\[
\mathcal G_g
:=\mathcal T^{a_0}\mathcal S\mathcal T^{a_1}
\mathcal S\cdots\mathcal S\mathcal T^{a_\ell}.
\]

\begin{lemma}\label{lem:gaussian-word-estimate}
Fix $z\in\mathbb C$ with $\operatorname{Re}z>0$. There are complex
numbers $b_g\ne0$ and $z_g$ with $\operatorname{Re}z_g>0$, and scalars
$u_{r,g}$ with $|u_{r,g}|=1$, such that
$\mathcal G_gG_z=b_gG_{z_g}$ and, for every $f_r\in\mathcal P_r$,
\begin{equation}\label{eq:gaussian-word-error}
\left\|u_{r,g}^{-1}\rho_r(\widetilde g)f_r-b_gG_{z_g}\right\|_2
\le
\|f_r-G_z\|_2+O_{g,z}(r^{-1/2}).
\end{equation}
\end{lemma}

\begin{proof}
Note that  $z\mapsto z-ia$ and $z\mapsto1/z$ preserve the right half-plane.
We apply  \eqref{eq:gaussian-generator-actions} successively along the
fixed word and obtain  complex numbers $b_g\ne0$ and $z_g$, with
$\operatorname{Re}z_g>0$, such that
$\mathcal G_gG_z=b_gG_{z_g}$.

Next apply \eqref{eq:sampled-T} and \eqref{eq:sampled-S}  from the  right to left to
$\widetilde g$. We have
\[
\rho_r(\widetilde T^a)G_{w,r}
=
\theta_m^a e^{-\pi ia/(4r)}G_{w-ia,r}, \qquad \rho_r(\widetilde S)G_{w,r}
=
(-1)^{(r+1)/2}w^{-1/2}G_{1/w,r}
+O_w(e^{-c_w r}).
\]
The product of the factors $\theta_m^a$ and $(-1)^{(r+1)/2}$
arising from this process is a scalar $u_{r,g}$ with
$|u_{r,g}|=1$. The remaining scalar factors, including
$e^{-\pi ia/(4r)}$ and $w^{-1/2}$, are incorporated into $b_{g,r}$.
 If we choose  a different lift $\widetilde g$ the
quantum operator changes  by a scalar of modulus one, which can also be
absorbed into $u_{r,g}$.
Using the norm preservation property at
each step, we obtain complex numbers $b_{g,r}$ such that
\[
\left\|
u_{r,g}^{-1}\rho_r(\widetilde g)G_{z,r}
-b_{g,r}G_{z_g,r}\right\|_2
=O_{g,z}(e^{-c_{g,z}r})
\]
for some $c_{g,z}>0$, and
$b_{g,r}=b_g+O_{g,z}(r^{-1})$.
The latter estimate comes from the finitely many factors
$e^{-\pi ia/(4r)}$ in \eqref{eq:sampled-T}.

By \eqref{eq:sampled-gaussian-L2} we have
\[
\|f_r-G_{z,r}\|_2
\le
\|f_r-G_z\|_2+O_z(r^{-1/2}),
\]
and since $u_{r,g}^{-1}\rho_r(\widetilde g)$ preserves the norm on
$\mathcal P_r$, the triangle inequality gives
\[
\begin{aligned}
&\left\|u_{r,g}^{-1}\rho_r(\widetilde g)f_r-b_gG_{z_g}\right\|_2\\
&\qquad\le
\|f_r-G_{z,r}\|_2
+O_{g,z}(e^{-c_{g,z}r})
+|b_{g,r}-b_g|\,\|G_{z_g,r}\|_2
+|b_g|\,\|G_{z_g,r}-G_{z_g}\|_2\\
&\qquad\le
\|f_r-G_z\|_2+O_{g,z}(r^{-1/2}),
\end{aligned}
\]
where we again used \eqref{eq:sampled-gaussian-L2}, now with parameter
$z_g$. This proves \eqref{eq:gaussian-word-error}.
\end{proof}

\subsection{Completion of the proof of Theorem~\ref{thm:gluing-criterion}}
Write $\psi=g\circ\iota$ as in
Proposition~\ref{prop:quantum-gluing}, and fix a
word for \(g\) and a lift \(\widetilde g\). Changing the lift only multiplies the quantum operator by a scalar
of unit modulus. We fix a lift throughout and the absolute values below are independent of
the choice of lift.

Since the quantities below are unchanged by changing the lift, we write
$\rho_r(g)$ instead of $\rho_r(\widetilde g)$.
Next we apply Lemma~\ref{lem:gaussian-word-estimate} with
$f_r:=F_{r,K_1}$ 
and $z={z_1}$.
Since $\overline{G_{z_1}}=G_{\overline{z_1}}$, hypothesis~\textup{(b)} of the statement of the theorem
gives
\[
\|f_r-G_z\|_2
=
\|F_{r,K_1}-G_{z_1}\|_2
=o(r^{-1/4}).
\]
Thus, for some $b_g\ne0$ and $z_g$ with
$\operatorname{Re}z_g>0$,
\begin{equation}\label{eq:theorem-word-error}
\left\|u_{r,g}^{-1}\rho_r(\widetilde g)f_r-b_gG_{z_g}\right\|_2
=o(r^{-1/4}).
\end{equation}
Next we set 
$h_r:=\overline{F_{r,K_2}}$. Since \(h_r\) is uniformly bounded and is zero outside
\([0,m/\sqrt r)\), and since \(r=2m+1\), there is a constant \(C\) independent of \(r\), so that
$\|h_r\|_2^2
\leq
C^2\frac{m}{\sqrt r}
=
O(\sqrt r)$ and consequently 
$\|h_r\|_2=O(r^{1/4})$.
Therefore, by the Cauchy--Schwarz inequality,
\[
\begin{aligned}
\left|
\left\langle h_r,u_{r,g}^{-1}\rho_r(g)f_r\right\rangle
-
\left\langle h_r,b_gG_{z_g}\right\rangle
\right| \
\leq
\|h_r\|_2
\left\|
u_{r,g}^{-1}\rho_r(g)f_r-b_gG_{z_g}
\right\|_2 .
\end{aligned}
\]
On the other hand by  \eqref{eq:theorem-word-error}, we have
\[
\left\|
u_{r,g}^{-1}\rho_r(g)f_r-b_gG_{z_g}
\right\|_2
=
o(r^{-1/4}).
\]
Combining the last two estimates gives
\[
\left|
\left\langle h_r,u_{r,g}^{-1}\rho_r(g)f_r\right\rangle
-
\left\langle h_r,b_gG_{z_g}\right\rangle
\right|
\leq
O(r^{1/4})\,o(r^{-1/4})
=
o(1), 
\]
and thus
\[
\left\langle h_r,u_{r,g}^{-1}\rho_r(g)f_r\right\rangle
-
\left\langle h_r,b_gG_{z_g}\right\rangle
\longrightarrow 0.
\]
Moreover, $h_r$ converges pointwise to $G_{\overline{z_2}}$. Since $h_r$ is
uniformly bounded, we have $\operatorname{Re}z_g>0$, and $\overline{G_{\overline{z_2}}}=G_{z_2}$ dominated convergence
gives
\[
\langle h_r,b_gG_{z_g}\rangle
\longrightarrow
b_g\int_0^\infty e^{-\pi(z_g+z_2)x^2}\,dx
=
\frac{b_g}{2\sqrt{z_g+z_2}}
\neq0.
\]
Taking absolute values and using $|u_{r,g}|=1$, we obtain a constant
$C_g>0$ such that
\[
\left|
\left\langle {\overline {F_{r,K_2}}},
\rho_r(\widetilde g) {F_{r,K_1}}\right\rangle
\right|
\longrightarrow C_g.
\]

Set \(g'=RgR^{-1}\), where \(R=\operatorname{diag}(-1,1)\) is
the peripheral reflection matrix from the proof of
Proposition~\ref{prop:quantum-gluing}.
 By the formulas in Proposition~\ref{prop:extended-torus-representation} 
\(\rho_r(\widetilde{g'})\) agrees with
\(\overline{\rho_r(\widetilde g)}\) up to a scalar of unit
modulus.  Indeed, \(RSR^{-1}=S^{-1}\) and \(RTR^{-1}=T^{-1}\), while
\(\rho_r(\widetilde S)\) is real and involutive and
\(\rho_r(\widetilde T)\) is diagonal and unitary.
Applying the above limit to \(g'\) gives
$$
\left|
  \left\langle F_{r,K_2},
  \rho_r(\widetilde g)\overline{F_{r,K_1}}\right\rangle
\right|
=
\left|
  \left\langle \overline{F_{r,K_2}},
  \rho_r(\widetilde{g'})F_{r,K_1}\right\rangle
\right| 
\longrightarrow C_{g'}>0.$$
By the definitions of $F_{r,K_1},F_{r,K_2}$ and
Proposition~\ref{prop:quantum-gluing},
\begin{equation}\label{eq:general-RT-asymptotic}
|\RT_r(M_\psi;q)|
=\eta_r^2\sqrt r\,|J_m(K_1;t)J_m(K_2;t)|\,(C_{g'}+o(1)).
\end{equation}
In particular, these invariants are nonzero for all sufficiently large
odd $r$. Since $\log(\eta_r^2\sqrt r)=O(\log r)$,
\eqref{eq:criterion-top-growth} implies
\begin{equation}\label{eq:general-RT-rate}
\lim_{r\to\infty}\frac1r\log|\RT_r(M_\psi;q)|
=\frac{\Vol(E_{K_1})+\Vol(E_{K_2})}{4\pi}.
\end{equation}
Equation~\eqref{eq:tv-rt-roberts} gives the asserted Turaev--Viro
limit.

Finally, the nontriviality of the knots implies that the gluing torus
is incompressible. Additivity of simplicial volume along this torus
gives $\Vol(M_\psi)=\Vol(E_{K_1})+\Vol(E_{K_2})$; see
\cite[Theorem~2.2(3)]{DKGromov}.
$\hfill\square$

\smallskip

\begin{remark}\label{rem:mirror}
Suppose that \(K_1,K_2\) satisfy the hypotheses of Theorem~\ref{thm:gluing-criterion}.
Then the hypotheses also hold if either or both knots are replaced
by their mirror images.
Indeed, the mirror identity for the colored Jones polynomials gives
$J_n(K_j^*;t)=\overline{J_n(K_j;t)}$ and
  $ F_{r,K_j^*}=\overline{F_{r,K_j}}$.  Hence condition \((a\)) of the statement of the theorem is preserved under taking mirror images.
  For part \((b)\),  note that we have
\[
  \|F_{r,K_1^*}-G_{\overline{z_1}}\|_2
  =
  \|F_{r,K_1}-G_{z_1}\|_2
  =o(r^{-1/4}).
\]
For part \((c)\), note that \(F_{r,K_2^*}\) has the same uniform bound as
\(F_{r,K_2}\) and converges pointwise to \(G_{\overline{z_2}}\).
Finally, \(\operatorname{Re}\overline{z_j}=\operatorname{Re}z_j\),
so the required conditions on the Gaussian parameters are preserved.
\end{remark}

We close the section with the proof of  Theorem \ref{combined} stated in the Introduction:

\begin{proof}The representation-volume inequality follows from
Theorem~\ref{thm:rep-double-figure-eight} when $K_1$ is hyperbolic and from
Theorem~ \ref{thm:torus-figure-eight} when $K_1$ is a nontrivial torus knot.
The second conclusion follows from Theorem~\ref{thm:gluing-criterion} applied to $\psi^{-1}$ if the hypotheses hold in the order $(K_2,K_1)$.\end{proof}
\medskip

\section{The volume conjecture for twisted doubles of the figure eight}\label{sec:quantum-double-figure8}
Consider a 3-manifold $M_\psi$ obtained by gluing two copies of $E_{4_1}$ by an orientation-reversing homeomorphism $\psi: \partial E_{4_1}\longrightarrow  \partial E_{4_1}$.
By Theorem~\ref{thm:rep-double-figure-eight}
every such   $M_\psi$  has
representation volume strictly less than the simplicial
volume which is  $v_3\lVert M_\psi\rVert$. The main
result of this section is to prove the Turaev--Viro volume conjecture for $M_\psi$. Combining Theorem~\ref{thm:rep-double-figure-eight} with Theorem~\ref{thm:quantum-main} gives Theorem~\ref{thm:intro-double} of the Introduction.

We write \(V_{4_1}:=\operatorname{Vol}(E_{4_1})=2v_3\).

\begin{theorem}\label{thm:quantum-main}
For every orientation-reversing homeomorphism
$\psi:\partial E_{4_1}\to\partial E_{4_1}$,
\[
 \lim_{\substack{r\to\infty\\r\text{ odd}}}
 \frac{2\pi}{r}\log\TV_r(M_\psi;q)
 =v_3\lVert M_\psi\rVert=4v_3=2V_{4_1}.
\]
\end{theorem}
Throughout this section, $J_n(4_1;t)$ denotes the unreduced colored Jones
polynomial of the figure-eight knot, normalized so that
$J_n(\bigcirc;t)=[n]$.
Thus
$
J_n(4_1;t)=[n]J_n'(4_1;t),$
and
\begin{equation}\label{state}
 \mathbf J_r(4_1)=\sum_{n=1}^m(-1)^{m-n}J_n(4_1;t)e_n.
 \end{equation}
 Since the  knot $4_1$ is amphicheiral, we have
$\overline{\mathbf J_r(4_1)}=\mathbf J_r(4_1)$.
By Proposition~\ref{prop:quantum-gluing},
\[
\left|\operatorname{RT}_r(M_\psi;q)\right|
=
\eta_r^2
\left|
\left\langle
\mathbf J_r(4_1),
\rho_r(\widetilde g)\mathbf J_r(4_1)
\right\rangle
\right|.
\]

\begin{remark} {\rm In the case where the  gluing map $\psi$ is the involution $\iota$,
Proposition \ref{prop:quantum-gluing} gives a sum
of nonnegative
summands, and its exponential growth is determined by the results of
\cite[Section~4.1]{DKY2018}. If $\psi\neq \iota$, the factors $ \rho_r(\widetilde g)$  introduce oscillation
 and the positive-sum argument used in \cite{DKY2018}
 is not sufficient to control cancellations.  Our proof below can  be
viewed as a twisted generalization of the figure-eight analysis in
\cite{DKY2018}.}
\end{remark}

The strategy of the proof is to (i) determine the exponential growth of the central term \(J_m(4_1;t)\) (Lemma~\ref{lem:top}); (ii)
obtain a uniform asymptotic bound for
\(J_{m-s}(4_1;t)/J_m(4_1;t)\) when \(s=O(\sqrt r)\) (Lemma~\ref{lem:local-figure8}); (iii) prove the uniform bounds needed for the remaining colors (Lemma~\ref{lem:global-domination}); and (iv) prove the quantitative \(L^2\) estimate of Lemma~\ref{lem:quantitative-figure8}. These results verify the hypotheses of Theorem~\ref{thm:gluing-criterion}.

\subsection{Auxiliary lemmas}
For $0\le s\le m-1$ and $0\le j\le m-s-1$, set
\begin{equation}\label{eq:habiro-factorial}
 P_{s,j}
 :=(-1)^j\frac{\{m-s+j\}_r!\,\{m-s-1\}_r!}
      {\{m-s\}_r!\,\{m-s-j-1\}_r!}
  =\prod_{k=1}^{j}
 \left(
 2\cos\frac{4\pi(m-s)}{r}
 -2\cos\frac{4\pi k}{r}
 \right),
 \end{equation}
where   $ \{k\}_r=2\sin\frac{2\pi k}{r}$, $\{k\}_r!=\prod_{h=1}^{k}\{h\}_r$
and $P_{s,0}=1$.
The Habiro--Le formula for the colored Jones polynomial of $4_1$, as described in  \cite[Section~4.1]{DKY2018},
becomes
 \begin{equation}\label{eq:habiro}
 J_{m-s}(4_1;t)=[m-s]\sum_{j=0}^{m-s-1}P_{s,j}.
\end{equation}

{For $r=2m+1$, using the identity}
$2\cos A-2\cos B
 =-4\sin\frac{A+B}{2}\sin\frac{A-B}{2}$, we can write
$
 2\cos\frac{4\pi(m-s)}r-2\cos\frac{4\pi k}r
 =4\sin\frac{(2k-2s-1)\pi}{r}
    \sin\frac{(2k+2s+1)\pi}{r}.$
Multiplying over $k=1,\ldots,j$ and reindexing gives
\begin{equation}\label{eq:Psj}
 P_{s,j}=4^j
 \prod_{u=s+1}^{s+j}\sin\frac{(2u+1)\pi}{r}
 \prod_{u=-s}^{j-s-1}\sin\frac{(2u+1)\pi}{r}.
\end{equation}
Using that 
$ \sin\frac{(-2u-1)\pi}{r}=-\sin\frac{(2u+1)\pi}{r}
 $ and $
 \frac{[m-s]}{[m]}
 =\frac{\sin((2s+1)\pi/r)}{\sin(\pi/r)}$,  after 
cancellations, we get
\begin{equation}\label{eq:ratio-product}
 \frac{[m-s]P_{s,j}}{[m]P_{0,j}}
 =(-1)^s\prod_{h=1}^{s}
 \frac{\sin((2j+2h+1)\pi/r)}
      {\sin((2j-2h+1)\pi/r)},
 \qquad j\ge s.
\end{equation}
The fact that $J_m(4_1;t)$ grows exponentially and its exponential  growth rate is determined by the volume of $E_{4_1}$  follows from  \cite[Theorem~4.1]{DKY2018}.  The next lemma  proves the stronger quantitative
estimates needed for the local asymptotic and the control of the
twisted sum.

\begin{lemma}\label{lem:top}
There is $D>0$ such that, for all sufficiently large odd integers
$r=2m+1$,
we have
\begin{equation}\label{eq:top-rate}
 r^{-D}e^{V_{4_1}r/(4\pi)}
 \le J_m(4_1;t)\le
 r^De^{V_{4_1}r/(4\pi)}.
\end{equation}
In particular, we have
$\lim_{\substack{r\to\infty\\r\text{ odd}}}\frac1r\log J_m(4_1;t)
 =\frac{V_{4_1}}{4\pi}$.
\end{lemma}

\begin{proof}
Define the function
\begin{equation}\label{eq:Phi}
 \Phi(x,y)
 :=
 -\frac{1}{2\pi}
 \left[
 \Lambda\bigl(2\pi(x+y)\bigr)
 +
 \Lambda\bigl(2\pi(y-x)\bigr)
 \right] \ {\rm where} \
 \Lambda(\theta):=-\int_0^\theta \log|2\sin u|\,du,
\end{equation}
where $\Lambda$ is the Lobachevsky function.
For \(0\le s\le m-1\) and \(0\le j\le m-s-1\), set
\(x:=s/r\) and \(y:=j/r\).  By \cite[Lemma~4.3]{DKY2018} we have
\begin{equation} \label{DKYest}
r^{-1}\log|\{n\}_r!|=-(2\pi)^{-1}
\Lambda(2\pi n/r)+O((\log r)/r),\end{equation} uniformly
for \(0\le n<r\).
Note that the estimate also applies when \(n>r/2\) since we may
 reduce the range to \(n<r/2\) using the identity $
|\{n\}_r!|\,|\{r-1-n\}_r!|=r$.

Apply this estimate from  \eqref{DKYest} to the four
factorials  involved in the definition of $P_{s,j}$ in \eqref{eq:habiro-factorial}.  Since
\(m/r=(r-1)/2r=1/2-1/(2r)\), their arguments differ by \(O(r^{-1})\) from
\(\pi+2\pi(y-x)\), \(\pi-2\pi x\), \(\pi-2\pi x\), and
\(\pi-2\pi(x+y)\), respectively.  
\smallskip

\noindent
\textbf{Claim.}
There is a constant $C>0$ such that, for every $\theta\in\mathbb R$
and every $0<|\delta|\leq 1/2$,
\[
|\Lambda(\theta+\delta)-\Lambda(\theta)|
\leq
C|\delta|
\left(1+\log\frac{1}{|\delta|}\right).
\]

\noindent
\textit{Proof of the claim.}
By the definition of $\Lambda$ we have $ \Lambda'(u)=-\log|2\sin u|$
for $u\notin\pi\mathbb Z$. 
Let $I=[\min\{\theta,\theta+\delta\},
\max\{\theta,\theta+\delta\}]$. Therefore,
\[
|\Lambda(\theta+\delta)-\Lambda(\theta)|
\leq \int_I \bigl|\log|2\sin u|\bigr|\,du.
\]

The function $\log|2\sin u|$ is uniformly bounded outside the
intervals
$\{u:|u-k\pi|\leq 1/2\}$, $k\in\mathbb Z$.
Near $k\pi$, we have
$ \sin u=(-1)^k(u-k\pi)+O\bigl((u-k\pi)^3\bigr)$.
Hence, there is a constant $C_1>0$, independent of $k$,
such that, whenever $0<|u-k\pi|\leq 1/2$,
\[
  |\log|2\sin u||
  \leq C_1+|\log|u-k\pi||.
\]
Since $I$ has length $|\delta|\leq 1/2$, it meets at most one of
the above intervals. On either side of $k\pi$, the integral of
$|\log|u-k\pi||$ over an interval of length at most $|\delta|$ is
bounded by
$ \int_0^{|\delta|}|\log x|\,dx$.
Thus we have
\[
  \int_I |\log|2\sin u||\,du
  \leq C_2|\delta|
       +2\int_0^{|\delta|}|\log x|\,dx.
\]
Since $0<|\delta|\leq 1/2$, we have 
\[
  \int_0^{|\delta|}|\log x|\,dx
  =|\delta|\left(1+\log\frac{1}{|\delta|}\right).
\]
Now it follows that
\[
  |\Lambda(\theta+\delta)-\Lambda(\theta)|
  \leq C|\delta|
  \left(1+\log\frac{1}{|\delta|}\right),
\]
uniformly in $\theta$. This proves the claim. \(\diamond\)

\medskip

\vskip 0.1in

Now using
\(\Lambda(\theta+\pi)=\Lambda(\theta)\) and
\(\Lambda(\pi-\theta)=-\Lambda(\theta)\), we obtain
\begin{equation}\label{eq:potential-est}
 \frac1r\log|P_{s,j}|
 =
 \Phi(s/r,j/r)
 +O\left(\frac{\log r}{r}\right).
\end{equation}

For \(s=0\), all \(P_{0,j}\) are positive. 
By \eqref{eq:Psj} and after cancelling common factors
\[
a_{r,j}
:=
\frac{P_{0,j+1}}{P_{0,j}}
=
4\sin\left(\frac{(2j+3)\pi}{r}\right)
 \sin\left(\frac{(2j+1)\pi}{r}\right)
=
2\cos\left(\frac{2\pi}{r}\right)
-
2\cos\left(\frac{4\pi(j+1)}{r}\right).
\]
Equation \eqref{eq:Phi} gives
\(\Phi(0,y)=-\pi^{-1}\Lambda(2\pi y)\).  The derivative of $\Phi(0,y)$ changes sign
from negative to positive at \(1/12\) and from positive to negative at
\(5/12\).  Since \(\Phi(0,0)=\Phi(0,1/2)=0\) and
\(\Phi(0,5/12)=\Lambda(\pi/6)/\pi=V_{4_1}/(4\pi)>0\), its unique
global maximum is at \(5/12\).

Suppose that \(P_{0,j}\) is maximal at  \(j=j_0\). The uniform estimate of
\eqref{eq:potential-est} implies  that \(j_0/r\to5/12\).

Viewing $a_{r,j}$ as a function of the real variable $j$, we have
$\frac{d a_{r,j}}{dj}
=
\frac{8\pi}{r}\sin\left(\frac{4\pi(j+1)}{r}\right)<0$
in a neighborhood of $5r/12$.
The unique solution of
\(a_{r,j}=1\)  in that neighborhood is \(5r/12+O(1)\), and hence
\(j_0=5r/12+O(1)\).
Moreover, for suitable constants \(0<c<C\) and \(\epsilon_0>0\),
independent of \(r\), one has
\(-C/r\le d(\log a_{r,j})/dj\le-c/r\) whenever
\(|j-5r/12|\le2\epsilon_0r\).
We claim that, after possibly decreasing \(\epsilon_0\), there exist {constants $c,C>0$} such that
\begin{equation}\label{eq:P-gaussian}
-C\frac{(j-j_0)^2}{r}-C
\leq
\log\left(\frac{P_{0,j}}{P_{0,j_0}}\right)
\leq
-c\frac{(j-j_0)^2}{r}+C,
\end{equation}
for all $j$ with  \(|j-j_0|\leq \epsilon_0 r\).

{To see this, for $j>j_0$, let $\xi_r$ be defined by
$a_{r,\xi_r}=1$, so that $\log a_{r,\xi_r}=0$.  Since
$0\le j_0-\xi_r\le1$, we have
$\sum_{k=j_0}^{j-1}(k-\xi_r)
 =\frac12(j-j_0)^2+O(j-j_0)$.
Integrating the above derivative inequality from $\xi_r$ to $k$,
summing over $k=j_0,\ldots,j-1$, and using the telescoping identity}
\[\frac{P_{0,j}}{P_{0,j_0}}
=
\prod_{k=j_0}^{j-1}\frac{P_{0,k+1}}{P_{0,k}}
=
\prod_{k=j_0}^{j-1}a_{r,k},\ {\rm and } \ 
\log\frac{P_{0,j}}{P_{0,j_0}}
=
\sum_{k=j_0}^{j-1}\log a_{r,k}.
\]
we obtain the  desired estimate.
The case $j<j_0$ is similar.

By \eqref{eq:potential-est}, the estimate \(j_0=5r/12+O(1)\), and
the value of the maximum of \(\Phi(0,\cdot)\), we have
\begin{equation}\label{eq:P0-maximum}
 \log P_{0,j_0}
 =
 \frac{V_{4_1}}{4\pi}r+O(\log r).
\end{equation}

Since \(j_0=5r/12+O(1)\), for all sufficiently large \(r\),
\(|j-j_0|>\epsilon_0r\) implies
\( |j/r-5/12|>\epsilon_0/2\).
The uniqueness of this maximum gives \(\delta>0\) such that
\(\Phi(0,y)\le\Phi(0,5/12)-\delta\) whenever
\(|y-5/12|\ge\epsilon_0/2\).  Combining this gap with
\eqref{eq:potential-est} and \eqref{eq:P0-maximum} gives constants
\(D_0,\gamma_0>0\) such that
\begin{equation}\label{eq:top-tail}
 P_{0,j}
 \le
 r^{D_0}e^{-\gamma_0r}P_{0,j_0},
 \qquad |j-j_0|>\epsilon_0r.
\end{equation}
The lower bound in \eqref{eq:P-gaussian}, summed over $|j-j_0|\le \sqrt r$, and the upper bound in \eqref{eq:P-gaussian}, summed over all $j={0,\ldots,m-1}$ with $|j-j_0|\le \epsilon_0r$, together with \eqref{eq:top-tail}, show that there are constants $c,C>0$, independent of $r$, such that
\begin{equation}\label{eq:apx}
c\sqrt r\,P_{0,j_0}
\leq
\sum_{j=0}^{m-1}P_{0,j}
\leq
C\sqrt r\,P_{0,j_0}.
\end{equation}

Since $[m]=(2\cos(\pi/r))^{-1}$ is bounded above and below by
positive constants independent of $r$,
equations \eqref{eq:habiro} and
\eqref{eq:P0-maximum} give \(J_m(4_1;t)>0\) and
\(\log J_m(4_1;t)=V_{4_1}r/(4\pi)+O(\log r)\).
This proves \eqref{eq:top-rate} and the stated limit.
\end{proof}

\medskip

To continue, let $j_0=5r/12+O(1)$ be as in the proof of Lemma~\ref{lem:top}.
Set
\begin{equation}\label{eq:local-figure8}
 w_{r,j}:=\frac{P_{0,j}}{\sum_{k=0}^{m-1}P_{0,k}},
 \qquad
 Q_{r,s,j}:=
 \prod_{h=1}^{s}
 \frac{\sin((2j+2h+1)\pi/r)}
      {\sin((2j-2h+1)\pi/r)},
\end{equation}
and note that we have  $w_{r,j}>0$, $\sum_j w_{r,j}=1$.

The next lemma provides a decomposition of the normalized colored Jones polynomial and quantitative local estimates  for the factors $Q_{r,s,j}$ that will be used in the proof of Lemma \ref{lem:quantitative-figure8}.

\begin{lemma}\label{lem:local-figure8}
We have
\begin{equation}
\frac{J_{m-s}(4_1;t)}{J_m(4_1;t)}
=
(-1)^s\sum_{j=s}^{m-s-1} w_{r,j}Q_{r,s,j}
+
\frac{[m-s]}{J_m(4_1;t)}
\sum_{j=0}^{\min\{s-1,m-s-1\}} P_{s,j}.
\label{local-decomposition}
\end{equation}
Moreover, there exist constants $\epsilon,\delta_0,C>0$ such that,
for all sufficiently large odd $r$, whenever
$0\le s\le \delta_0 r$ and
$|j-j_0|\le \epsilon r$, 
we have $s\le j\le m-s-1$ and
\begin{equation}\label{Taylor}
\left|
\log Q_{r,s,j}
+
\frac{2\pi\sqrt3}{r}s(s+1)
\right|
\le
C\left(
\frac{s(s+1)(|j-j_0|+1)}{r^2}
+
\frac{s^2(s+1)^2}{r^3}
\right).
\end{equation}
\end{lemma}

\begin{proof}
By the definition of $w_{r,j}$, we have $w_{r,j}>0$ and
$\sum_j w_{r,j}=1$. 
By \eqref{eq:habiro}, we  split the sum defining \(J_{m-s}(4_1;t)\)
into the ranges: $0\leq j\leq \min\{s-1,m-s-1\}$ and 
$s\leq j\leq m-s-1$,
interpreting either sum as zero when its index range is empty.

For $j\ge s$, \eqref{eq:ratio-product} gives
\[
\frac{[m-s]P_{s,j}}{[m]P_{0,j}}
=
(-1)^s Q_{r,s,j}.
\]
Also, we have $J_m(4_1;t)=[m]\sum_{k=0}^{m-1}P_{0,k}$, so
\[
\frac{[m]P_{0,j}}{J_m(4_1;t)}
=
w_{r,j}.
\]
Combining these identities proves \eqref{local-decomposition}.

To prove \eqref{Taylor}, 
we set
$\vartheta_j:=\frac{(2j+1)\pi}{r}$.
Since $j_0=5r/12+O(1)$, we have
$\vartheta_j-\frac{5\pi}{6}
=
O\left(\frac{|j-j_0|+1}{r}\right)$.
Choose $\epsilon,\delta_0>0$ sufficiently small so that, whenever
$|j-j_0|\le\epsilon r$, $0\le s\le\delta_0r$, and
$1\le h\le s$, the angles
$\vartheta_j\pm\frac{2\pi h}{r}$
lie in a fixed compact subinterval of $(\pi/2,\pi)$. After decreasing $\epsilon$ and $\delta_0$ if necessary,
we also have $s\le j\le m-s-1$. Since
$\vartheta_j-\frac{5\pi}{6}
=
O\left(\frac{|j-j_0|+1}{r}\right)$,
and the angle $\vartheta_j$ lies in a fixed compact subinterval of $(\pi/2,\pi)$,
the mean value theorem, together with $\cot(5\pi/6)=-\sqrt3$, gives
\[\cot\vartheta_j
=
-\sqrt3+
O\left(\frac{|j-j_0|+1}{r}\right).
\]
A Taylor expansion, uniformly on this compact interval, gives
\[
\log
\frac{\sin(\vartheta_j+2\pi h/r)}
     {\sin(\vartheta_j-2\pi h/r)}
=
\frac{4\pi h}{r}\cot\vartheta_j
+
O\left(\frac{h^3}{r^3}\right).\]
Combining the last two estimates, we obtain 
\[
\log
\frac{\sin(\vartheta_j+2\pi h/r)}
     {\sin(\vartheta_j-2\pi h/r)}
=
-\frac{4\pi\sqrt3\,h}{r}
+
O\left(
\frac{h(|j-j_0|+1)}{r^2}
+
\frac{h^3}{r^3}
\right).
\]
Summing over $1\le h\le s$, and using
\[
\sum_{h=1}^s h=\frac{s(s+1)}2,
\qquad
\sum_{h=1}^s h^3=O\bigl(s^2(s+1)^2\bigr),
\]
gives
\[
\left|
\log Q_{r,s,j}
+
\frac{2\pi\sqrt3}{r}s(s+1)
\right|
\le
C\left(
\frac{s(s+1)(|j-j_0|+1)}{r^2}
+
\frac{s^2(s+1)^2}{r^3}
\right).
\]
This proves \eqref{Taylor}.
\end{proof}


The next lemma gives uniform bounds of colored Jones polynomials for colors  away from the
central color \(m\).
The proof uses
Lemmas~\ref{lem:wong-au-full-height} and
\ref{lem:wong-au-half-color} from Appendix~\ref{app:wong-au}.

\begin{lemma}\label{lem:global-domination}
For every fixed $0<\delta_0<1/2$, there exist constants $C,D,\gamma>0$ such that, for all sufficiently large odd $r$,
\begin{equation}\label{eq:far}
|J_{m-s}(4_1;t)|
\le
Cr^D e^{-\gamma r}J_m(4_1;t),
\qquad
\delta_0r\le s\le m-1.
\end{equation}
\end{lemma}

\begin{proof}
Let \(\varepsilon_{\mathrm A}>0\) be the constant supplied by
Lemma~\ref{lem:wong-au-half-color}, and fix
\(0<\varepsilon<\varepsilon_{\mathrm A}\). Consider the compact set
\[
\mathcal K_{\delta_0,\varepsilon}
=
\left\{
(x,y)\in\mathbb R^2:
\delta_0\leq x\leq\frac12,\quad
0\leq y\leq\frac12-x,\quad
\left|x-\frac14\right|\geq\varepsilon
\right\}.
\]
The condition $x\ge\delta_0$ excludes
$(0,5/12)$, and $|x-1/4|\ge\varepsilon$ excludes $(1/4,1/6)$.
The function $\Phi$ is continuous on $\mathcal A$ and hence
Lemma~\ref{lem:wong-au-full-height} and compactness give $\gamma_1>0$
such that
\begin{equation}\label{eq:far-compact-gap}
 \Phi(x,y)\le \frac{V_{4_1}}{4\pi}-\gamma_1
 \qquad ((x,y)\in\mathcal K_{\delta_0,\varepsilon}).
\end{equation}

\underline{Suppose  that $s\ge\delta_0 r$ and
$|s/r-1/4|\ge\varepsilon$:} For every admissible $j$, the pair
$(s/r,j/r)$ lies in $\mathcal K_{\delta_0,\varepsilon}$. 
Equations~\eqref{eq:potential-est} and
\eqref{eq:far-compact-gap} imply, uniformly over the admissible
indices $j$, that
\[
 |P_{s,j}|
 \le Cr^D
 e^{
 \left(\frac{V_{4_1}}{4\pi}-\gamma_1\right)r
 }.
\]
Using this and the bound $|[m-s]|\le Cr$, and the fact that
there are at most $r$ summands gives
\[ 
 |J_{m-s}(4_1;t)|
 \le C_1r^{D_1}
 e^{
 \left(\frac{V_{4_1}}{4\pi}-\gamma_1\right)r
 }.
\]

\underline{Suppose that $|s/r-1/4|<\varepsilon$:} By
Lemma~\ref{lem:wong-au-half-color} there are constants $C_2, D_2,  \gamma_2>0$ such that we have
\begin{equation}\label{eq:far-near-half}
 |J_{m-s}(4_1;t)|
 \le C_2r^{D_2}e^{
 \left(\frac{V_{4_1}}{4\pi}-\gamma_2\right)r}.
\end{equation}
Combining the preceding bound with  \eqref{eq:far-near-half}, and using the lower bound
$J_m(4_1;t)\ge r^{-D}e^{V_{4_1}r/(4\pi)}$ from
Lemma~\ref{lem:top}, 
\[
 \frac{|J_{m-s}(4_1;t)|}{J_m(4_1;t)}
 \le C r^{D}e^{-\gamma r},
 \qquad \delta_0 r\le s\le m-1,
\]
where $\gamma=\min\{\gamma_1,\gamma_2\}>0$. This is
\eqref{eq:far}.
\end{proof}

For $0\le s\le m-1$, let
$I_{r,s}
=
\left[
\frac{s}{\sqrt r},
\frac{s+1}{\sqrt r}
\right)$.
Recall  that, with the notation and conventions  of
Section~\ref{embedding}, we think of 
the normalized state $F_{r,4_1}$ as a function
in $L^2(\mathbb R_{\geq 0})$ that is \[
F_{r,4_1}(x)
=
(-1)^s
\frac{J_{m-s}(4_1;t)}{J_m(4_1;t)}
\qquad
\text{for }x\in I_{r,s}.
\]
and zero outside the union of these intervals. See \eqref{stateim}.

\begin{lemma}\label{lem:quantitative-figure8}
The functions $F_{r,4_1}$ are uniformly bounded on $[0, \infty)$ and converge pointwise to $G_{2\sqrt3}$. Furthermore, we have
\begin{equation}\label{eq:quantitative-F8}
 \|F_{r,4_1}-G_{2\sqrt3}\|_2=O(r^{-1/2}).
\end{equation}
\end{lemma}

\begin{proof}
Multiplying \eqref{local-decomposition} by $(-1)^s$ gives the value of $F_{r,4_1}$ on each
interval $I_{r,s}$.
We use $w_{r,j}$, $Q_{r,s,j}$, and $\vartheta_j$ from the proof of
Lemma~\ref{lem:local-figure8}, and $j_0$ from the proof of
Lemma~\ref{lem:top}. Equations~\eqref{eq:P-gaussian},
\eqref{eq:top-tail}, and~\eqref{eq:apx} give
$\sum_{j=0}^{m-1}w_{r,j}(|j-j_0|+1)=O(\sqrt r)$.
Choose $\epsilon>0$ as in Lemma~\ref{lem:local-figure8}, and decrease $\delta_0>0$ if necessary so that $\delta_0<1/4$ and the conclusions 
of Lemmas~\ref{lem:local-figure8} and~\ref{lem:global-domination} hold.
Equations~\eqref{eq:P-gaussian},\eqref{eq:top-tail}, and~\eqref{eq:apx}  also show that
the sum of the weights with $|j-j_0|>\epsilon r$ is exponentially small  for each fixed $0<\epsilon\le\epsilon_0$, since the Gaussian bound on $\epsilon r<|j-j_0|\le\epsilon_0r$ contributes a factor $O(e^{-c\epsilon^2r})$.

\smallskip

For the proof, we distinguish three ranges of indices. 

\underline{Suppose that
$0\le s\le \delta_0 r$ and
$|j-j_0|\le \epsilon r$:} 
By \eqref{Taylor}, after decreasing $\epsilon$ and $\delta_0$ if necessary,
there is a constant $c>0$, independent of $r,s,j$, such that
\[
\log Q_{r,s,j}\le -\frac{c}{r}s(s+1).
\]
After decreasing $c$ if necessary, we also have
$-\frac{2\pi\sqrt{3}}{r}s(s+1)
\le -\frac{c}{r}s(s+1)$.
Thus every real number between these two exponents is at most
$-cs(s+1)/r$. Now the
mean value theorem gives
\[
\left|
Q_{r,s,j}
-e^{-\frac{2\pi\sqrt{3}}{r}s(s+1)}
\right|
\le
e^{-\frac{c}{r}s(s+1)}
\left|
\log Q_{r,s,j}
+\frac{2\pi\sqrt{3}}{r}s(s+1)
\right|.
\]
Substituting the Taylor estimate from \eqref{Taylor} into the last  inequality, we obtain
\[
\begin{aligned}
\left|
Q_{r,s,j}
-e^{-\frac{2\pi\sqrt{3}}{r}s(s+1)}
\right|
\le
C\frac{s(s+1)(|j-j_0|+1)}{r^2}
e^{-\frac{c}{r}s(s+1)}
+
C\frac{s^2(s+1)^2}{r^3}
e^{-\frac{c}{r}s(s+1)}.
\end{aligned}
\]
\smallskip

\underline{Suppose that $0\le s\le\delta_0 r$ and $|j-j_0|>\epsilon r$:}\ 
Since $j_0=5r/12+O(1)$, the condition
$|j-j_0|>\epsilon r$ implies that $j/r$ stays a fixed
positive distance from $5/12$. 
Hence, by Lemma~\ref{lem:wong-au-full-height} and
\eqref{eq:potential-est} 
there is $\gamma>0$ such that
$|P_{s,j}|
\le
C r^D
e^{(V_{4_1}/4\pi-\gamma)r}$.
Using the lower bound for $J_m(4_1;t)$ from Lemma~\ref{lem:top},
we obtain
\[
\frac{|P_{s,j}|}{J_m(4_1;t)}
\le
C r^D e^{-\gamma r}.
\]
Since there are only $O(r)$ such indices, their total
contribution is $O(r^D e^{-\gamma r})$ after changing $D$.
The same estimate applies to the terms with $j<s$, since then
$j/r\le s/r\le\delta_0$ and hence $j/r$ is also bounded away
from $5/12$.

Multiplying the bound for $|Q_{r,s,j}-e^{-2\pi\sqrt3 s(s+1)/r}|$ obtained from \eqref{Taylor} by $w_{r,j}$ and summing over
$|j-j_0|\le \epsilon r$, adding the tail estimate, and using
\[
\sum_j w_{r,j}=1,
\qquad
\sum_j w_{r,j}(|j-j_0|+1)=O(\sqrt r),
\]
we obtain, uniformly for $0\le s\le \delta_0r$,
\[
\left|
(-1)^s\frac{J_{m-s}(4_1;t)}{J_m(4_1;t)}
-
e^{-\frac{2\pi\sqrt3}{r}s(s+1)}
\right|
\le
Ce^{-\frac{c}{r}s(s+1)}
\left(
\frac{s(s+1)}{r^{3/2}}
+
\frac{s^2(s+1)^2}{r^3}
\right)
+
Cr^De^{-\gamma r}.
\]
The preceding estimate also gives the uniform boundedness and the pointwise convergence. Indeed, its right-hand side is uniformly bounded, and Lemma~\ref{lem:global-domination} gives the same conclusion when $s>\delta_0r$. If $x\in[0, \infty)$ is fixed and $x\in I_{r,s}$, then $s/\sqrt r\to x$, and hence the preceding estimate gives
\[ F_{r,4_1}(x)\longrightarrow e^{-2\pi\sqrt3 x^2}=G_{2\sqrt3}(x)\]
We now compare the preceding approximation with the midpoint
Gaussian $G_{2\sqrt3,r}$. Since
$s(s+1)=\left(s+\frac12\right)^2-\frac14$
we have
$e^{-\frac{2\pi\sqrt3}{r}s(s+1)}
=
e^{\frac{\pi\sqrt3}{2r}}
e^{-\frac{2\pi\sqrt3}{r}(s+\frac12)^2}$.
Hence we obtain
\[
\left|
e^{-\frac{2\pi\sqrt3}{r}s(s+1)}
-
e^{-\frac{2\pi\sqrt3}{r}(s+\frac12)^2}
\right|
\le
\frac{C}{r}e^{-cs^2/r}.
\]
Each interval $I_{r,s}$ has length $r^{-1/2}$.
Squaring the preceding estimate and integrating over
$I_{r,s}$ gives
\[
\int_{I_{r,s}}
\left|F_{r,4_1}-G_{2\sqrt3,r}\right|^2
\le
C r^{-3/2}
\left(
1+\frac{s^8}{r^4}
\right)e^{-2cs^2/r}
+
Cr^{D}e^{-2\gamma r}.
\]
Summing over $0\le s\le\delta_0r$, and using
\[
r^{-1/2}\sum_{s\ge0}
\left(
1+\frac{s^8}{r^4}
\right)e^{-2cs^2/r}
=O(1),
\]
we obtain
\[
\sum_{0\le s\le\delta_0r}
\int_{I_{r,s}}
\left|F_{r,4_1}-G_{2\sqrt3,r}\right|^2
=O(r^{-1}).
\]
\smallskip

\underline{Suppose that $s>\delta_0 r$:} By Lemma~\ref{lem:global-domination} we have
\[
\left|
\frac{J_{m-s}(4_1;t)}{J_m(4_1;t)}
\right|
\le
C r^D e^{-\gamma r}.
\]
On the other hand, since $s>\delta_0 r$, there is $c>0$ so that
$G_{2\sqrt3,r}|_{I_{r,s}}
=
e^{-\frac{2\pi\sqrt3}{r}(s+\frac12)^2}
\le e^{-c r}$.
Therefore the total contribution of the intervals with
$s>\delta_0r$ to
$\|F_{r,4_1}-G_{2\sqrt3,r}\|_2^2$
is exponentially small.
Combining this exponentially small contribution with the estimate on the range
$0\le s\le \delta_0r$, we obtain
$\|F_{r,4_1}-G_{2\sqrt3,r}\|_2^2=O(r^{-1})$.
Therefore,
$\|F_{r,4_1}-G_{2\sqrt3,r}\|_2=O(r^{-1/2})$.
Finally, by \eqref{eq:sampled-gaussian-L2} we have
$\|G_{2\sqrt3,r}-G_{2\sqrt3}\|_2=O(r^{-1/2})$.
Hence, by the triangle inequality,
\[
\begin{aligned}
\|F_{r,4_1}-G_{2\sqrt3}\|_2
&\le
\|F_{r,4_1}-G_{2\sqrt3,r}\|_2
+
\|G_{2\sqrt3,r}-G_{2\sqrt3}\|_2 \\
&=O(r^{-1/2}).
\end{aligned}\]
This proves \eqref{eq:quantitative-F8}.
\end{proof}

\subsection{Proof of Theorem~\ref{thm:quantum-main}}
We apply Theorem~\ref{thm:gluing-criterion} with
$K_1=K_2=4_1$ and $z_1=z_2=2\sqrt3$.
Lemma~\ref{lem:top} gives $J_m(4_1;t)\neq 0$ for all sufficiently large odd $r$, and that
 hypothesis~\textup{(a)} in the statement of the theorem holds.
 Lemma~\ref{lem:quantitative-figure8}  gives the uniform boundedness of $F_{r,4_1}$ and its
pointwise convergence to $G_{2\sqrt3}$, so hypothesis~(c) holds.
It also gives
\[
\|F_{r,4_1}-G_{2\sqrt3}\|_2=O(r^{-1/2})=o(r^{-1/4}),
\]
which is hypothesis~(b).
 The conclusion follows from
Theorem~\ref{thm:gluing-criterion}.
\qed


\section{The volume conjecture for twisted trefoil and figure eight gluings} \label{sec:quantum-trefoil-figure8}
  Let  $K$ denote the right-handed trefoil $3_1$ or its mirror  image $3_1^*$. In the notation of Section~\ref{sec:cutting-filling}, we take 
$K_1:=4_1$ and $K_2:=K$. 
 For an arbitrary orientation-reversing
homeomorphism $\psi:\partial E_{4_1}\to\partial E_{K}$, set
$N_\psi:=E_{4_1}\cup_\psi E_{K}$.  
The main
result of this section is the following theorem which  proves the Turaev--Viro invariants volume conjecture for $N_\psi$. 

\begin{theorem}\label{thm:quantum-trefoil-figure8}
For every orientation-reversing homeomorphism
$\psi:\partial E_{4_1}\to\partial E_{K}$,
\[
 \lim_{\substack{r\to\infty\\r\text{ odd}}}
 \frac{2\pi}{r}\log\TV_r(N_\psi;q)
 =\Vol(N_\psi)=2v_3=V_{4_1}.
\]
\end{theorem}

By
Theorem~\ref{thm:torus-figure-eight}, applied to the inverse gluing map, the
{maximal representation volume of $N_\psi$ is strictly smaller
than its simplicial volume $v_3\lVert N_\psi\rVert$ and by Corollary~\ref{cor:explicit-zero}  the former can be zero.}
Combining Theorem~\ref{thm:torus-figure-eight} with Theorem~\ref{thm:quantum-trefoil-figure8} gives Theorem~\ref{thm:intro-mixed} of the Introduction.

For the trefoil, we use the same unreduced normalization and write
$J_n(3_1;t)=[n]J'_n(3_1;t)$.

\subsection{Auxiliary lemmas}
We fix the right-handed convention by the degree-two value
$ J_2(3_1;t)=[2](t^{-1}+t^{-3}-t^{-4})$.
Specializing Morton's zero-framed formula
\cite[Section~3]{Morton1995} to the $(2,3)$-torus knot and rewriting it
in the variables $q=e^{2\pi i/r}$ and $t=q^2$ used here gives,
\begin{equation}\label{eq:morton-trefoil}
 J_n(3_1;t)
 =\frac{(-1)^n}{2i\sin(2\pi/r)}
 e^{-\frac{6\pi i}{r}(n^2-1)}\widetilde G_{r,n},
\end{equation}
where
\begin{equation}\label{eq:G}
 \widetilde G_{r,n}:=\sum_{\ell=-n+1}^{n}(-1)^\ell
 e^{\frac{2\pi i}{r}(3\ell^2-\ell-1)}.
\end{equation}

The next lemma establishes the asymptotic estimates for the colored Jones polynomial of the trefoil that we need in the proof
of Theorem \ref{thm:quantum-trefoil-figure8}.
\begin{lemma}\label{lem:Gcentral}
For all sufficiently large odd $r$, we have
$J_m(3_1;t)\neq 0$ and
\[
\lim_{\substack{r\to\infty\\ r\ {\rm odd}}}
\frac1r\log |J_m(3_1;t)|=0.
\]
Moreover, there is a constant $C>0$ such that
$|F_{r,3_1}(x)|\le C$
for all sufficiently large odd $r$ and all $x\in\mathbb R_{\geq 0}$,
and $F_{r,3_1}(x)\to G_{6i}(x)$ for every fixed $x\in\mathbb R_{\geq 0}$.
\end{lemma}

\begin{proof} 
We first estimate the central color. Let
$\phi_r(x):=\frac{3x^2-x-1}{r}+\frac{x}{2}$
and consider the sum $\widetilde G_{r,m}$ of \eqref{eq:G} with $n=m$.

Let  $k\in\mathbb Z$.
For  all sufficiently large  $r=2m+1$
 the equation
$\phi_r'(x)=k$ has solutions that lie in $[-m+1,m]$ exactly when $ k=-2,-1,0,1,2,3$.
 These solutions are
$a_{k,r}:=\frac r6\left(k-\frac12+\frac1r\right)$.

Fix $R\ge1$.
For all sufficiently large $r$, the six intervals
$I_{k,r}:=[a_{k,r}-R\sqrt r,\;a_{k,r}+R\sqrt r]$, for
$ k=-2,-1,0,1,2,3$,
are  mutually disjoint and contained in $(-m+1,m)$.
We will split the sum $\widetilde G_{r,m}$  into sums
over these
subintervals. 
\vskip 0.1in

\underline{First we  evaluate the  contribution to $\widetilde G_{r,m}$ from the terms  in the intervals $I_{k,r}$:} For fixed $R>0$, consider one of the intervals $I_{k,r}$.
The Taylor expansion of $\phi_r$ at $a_{k,r}$ reduces to
$\phi_r(\ell)
=
k\ell+\phi_r(a_{k,r})-ka_{k,r}
+\frac{3}{r}(\ell-a_{k,r})^2.
$
Since $k,\ell\in\mathbb Z$ and therefore
$e^{2\pi i k\ell}=1$, we have
\[
\begin{aligned}
\sum_{\ell\in I_{k,r}\cap\mathbb Z} e^{2\pi i\phi_r(\ell)}
&=
e^{2\pi i(\phi_r(a_{k,r})-ka_{k,r})}
\sum_{\ell\in I_{k,r}\cap\mathbb Z}
\exp\!\left(\frac{6\pi i}{r}(\ell-a_{k,r})^2\right)\\
&=
\sqrt r\,
e^{2\pi i(\phi_r(a_{k,r})-ka_{k,r})}
\left[
\frac{1}{\sqrt r}
\sum_{\ell\in I_{k,r}\cap\mathbb Z}
\exp\!\left(\frac{6\pi i}{r}(\ell-a_{k,r})^2\right)
\right]\\
&=
\sqrt r\,
e^{2\pi i(\phi_r(a_{k,r})-ka_{k,r})}
\left(
\int_{-R}^{R} e^{6\pi i x^2}\,dx+o_R(1)
\right).
\end{aligned}
\]
Here, in the last equality, we used the Riemann-sum approximation, since
the points
$\frac{\ell-a_{k,r}}{\sqrt r}$, $\ell\in I_{k,r}\cap\mathbb Z$
lie in $[-R,R]$ and are spaced by $1/\sqrt r$.

To compute the total contribution over these six intervals, let
$u:=k-\frac12$.
A direct computation gives
$
\phi_r(a_{k,r})-ka_{k,r}
=
-\frac{ru^2}{12}-\frac{u}{6}-\frac{13}{12r}$.
As $k$ ranges from $-2$ to $3$, the corresponding values of $u$ are in
$U:=\{-\frac52,-\frac32,-\frac12,\frac12,\frac32,\frac52\}$.
Hence, we have
\[
\begin{aligned}
\sum_{k=-2}^{3}
\sum_{\ell\in I_{k,r}\cap\mathbb Z} e^{2\pi i\phi_r(\ell)}
=
\sqrt r\,e^{-\frac{13\pi i}{6r}}
\left(\int_{-R}^{R}e^{6\pi ix^2}\,dx+o_R(1)\right)  
\times
\sum_{u\in U}
e^{-\frac{\pi i ru^2}{6}-\frac{\pi i u}{3}}.
\end{aligned}
\]

\vskip 0.1in

\underline{ Now we  estimate the contribution from the other seven subintervals:}
Let $J$ be any  of these intervals. 

For consecutive integers $\ell,\ell+1\in J$, we have
\[
d_\ell:=\phi_r(\ell+1)-\phi_r(\ell)
=\frac12+\frac{6\ell+2}{r}
=\phi_r'\left(\ell+\frac12\right).
\]
Since $\ell,\ell+1\in J$, their midpoint $\ell+\frac12$ also
lies in $J$. Thus the bounds for $\phi_r'$ below give the
corresponding bounds for these differences $d_\ell$.
Set $\delta_r=6R/\sqrt r$. Since $\phi_r''=6/r$
and $\phi_r'(a_{k,r})=k$, we have
$\phi_r'(a_{k,r}\pm R\sqrt r)=k\pm\delta_r$. Thus, on the interval $J$ that is between
 $I_{k,r}$ and $I_{k+1,r}$,
\[
 k+\delta_r\le \phi_r'(x)\le k+1-\delta_r.
\]
The same bounds hold on the two end intervals with $k=-3$ on the left
and $k=3$ on the right.  Applying Lemma~\ref{lem:exponential-sums} (a)  we obtain
$\left|
\sum_{\ell\in J\cap\mathbb Z}e^{2\pi i\phi_r(\ell)}
\right|
=O\!\left(\frac{\sqrt r}{R}\right)$ and since we have
 only seven such intervals, their total contribution is
$O\!\left(\frac{\sqrt r}{R}\right)$.

Combining the preceding estimates, for every fixed $R\ge1$, we obtain
\[
\begin{aligned}
\widetilde G_{r,m}
=
\sqrt r\,e^{-\frac{13\pi i}{6r}}
\left(\int_{-R}^{R}e^{6\pi ix^2}\,dx+o_R(1)\right) 
\times
\sum_{u\in U}
e^{-\frac{\pi i ru^2}{6}-\frac{\pi i u}{3}}
+O\!\left(\frac{\sqrt r}{R}\right),
\end{aligned}
\]
Letting first $r\to\infty$ and then $R\to\infty$, and using
$\int_{-\infty}^{\infty}e^{6\pi ix^2}\,dx
=\frac{e^{\pi i/4}}{\sqrt6},$
we obtain
\[
\widetilde G_{r,m}
=
\sqrt{\frac r6}\,e^{\pi i/4}
\sum_{u\in U}
e^{-\frac{\pi i ru^2}{6}-\frac{\pi i u}{3}}
+o(\sqrt r).
\]
Next we pair the terms corresponding
to $u$ and $-u$.  We obtain
\[
\begin{aligned}
\sum_{u\in U}
e^{-\frac{\pi i ru^2}{6}-\frac{\pi i u}{3}}
=
2\sum_{0<u\in U}
e^{-\frac{\pi i ru^2}{6}}
\cos\!\left(\frac{\pi u}{3}\right)
=
\sqrt3\,e^{-\pi i r/24}
-\sqrt3\,e^{-25\pi i r/24}.
\end{aligned}
\]
Since $r$ is odd,
$e^{-25\pi i r/24}
=
e^{-\pi i r/24}e^{-\pi i r}
=
-e^{-\pi i r/24},$
and hence
$
\sum_{u\in U}
e^{-\frac{\pi i ru^2}{6}-\frac{\pi i u}{3}}
=
2\sqrt3\,e^{-\pi i r/24}$.
Hence we have
\begin{equation} \label{central}
\widetilde G_{r,m}
=
\sqrt{\frac r6}\,e^{\pi i/4}
\left(2\sqrt3\,e^{-\pi i r/24}\right)
+o(\sqrt r)
=
\sqrt{2r}\,
e^{-\frac{\pi i}{24}(r-6)}
+o(\sqrt r), 
\end{equation}
and in particular, $|\widetilde G_{r,m}|\sim\sqrt{2r}$. By
\eqref{eq:morton-trefoil} and $\sin(2\pi/r)\sim2\pi/r$, we obtain
\[
 |J_m(3_1;t)|
 =\frac{|\widetilde G_{r,m}|}{2|\sin(2\pi/r)|}
 \sim\frac{\sqrt2}{4\pi}r^{3/2}.
\]
In particular, $J_m(3_1;t)\neq 0$ for all sufficiently large odd $r$, and
\[
\lim_{\substack{r\to\infty\\ r\ {\rm odd}}}
\frac1r\log |J_m(3_1;t)|=0.
\]

We next prove the uniform bound. Write
$\widetilde G_{r,n}
=
\sum_{\ell=-n+1}^{n} e^{2\pi i\phi_r(\ell)},$ as before.
After the change of variables $j=\ell+n$, we obtain a sum over 
$1\le j\le 2n$. 
By applying Lemma~\ref{lem:exponential-sums}\((b)\)  with the parameter $m$ there equal to
$2n$,
\(\delta=\sqrt{6/r}\), and \(\alpha=1\), we obtain
\[
|\widetilde G_{r,n}|
\leq C\left(2n\sqrt{\frac{6}{r}}+\sqrt{\frac{r}{6}}\right).
\]
Since $1\le n\le m=(r-1)/2$, the right-hand side is bounded by
$C'\sqrt r$ and hence
$|\widetilde G_{r,n}|\le C'\sqrt r$ for all
$ 1\le n\le m$.

By \eqref{eq:morton-trefoil},
all the factors multiplying $\widetilde G_{r,n}$ have absolute value
independent of $n$. Hence, for $0\le s\le m-1$,
\[
\left|
\frac{J_{m-s}(3_1;t)}{J_m(3_1;t)}
\right|
=
\frac{|\widetilde G_{r,m-s}|}
     {|\widetilde G_{r,m}|}.
\]
By the central-color asymptotic above,
$|\widetilde G_{r,m}|\sim\sqrt{2r}$,
so there is a constant $c>0$ such that
$|\widetilde G_{r,m}|\ge c\sqrt r,$
for all sufficiently large odd $r$. On the other hand,
the preceding bound, applied with $n=m-s$, gives
$|\widetilde G_{r,m-s}|\le C'\sqrt r$.
It follows that
\[
\sup_{0\le s\le m-1}
\left|
\frac{J_{m-s}(3_1;t)}{J_m(3_1;t)}
\right|
\le \frac{C'}{c}.
\]
Hence, by the definition of $F_{r,3_1}$, the functions
$F_{r,3_1}$ are uniformly bounded on $\mathbb R_{\geq 0}$.

It remains to prove the pointwise convergence. To that end set $n=m-s$. Since
$n^2-m^2=-rs+s(s+1)$,
taking the ratio in \eqref{eq:morton-trefoil}  gives
$$
\frac{{J_{m-s}(3_1;t)}}
     {{J_m(3_1;t)}}
=
(-1)^s
e^{\frac{-6\pi i}{r}s(s+1)}
\frac{{\widetilde G_{r,m-s}}}
     {{\widetilde G_{r,m}}}.
$$
Thus it remains to show that
$\frac{\widetilde G_{r,m-s}}{\widetilde G_{r,m}}
=1+o(1)$,
uniformly for $0\le s\le R\sqrt r$.

The difference $\widetilde G_{r,m}-\widetilde G_{r,m-s}$ splits into two blocks: A block for indices
$-m+1\le \ell\le -m+s$ and a second one for
$m-s+1\le \ell\le m$.
For the first block, using the fact that
the differences
$d_\ell=\phi_r(\ell+1)-\phi_r(\ell)
      =\frac12+\frac{6\ell+2}{r}$
are increasing, $m=(r-1)/2$ and $s\le R\sqrt r$, we obtain
$d_\ell=-\frac52+O_R(r^{-1/2})$. Similarly, for the second block
we have
$d_\ell=\frac72+O_R(r^{-1/2})$.
Applying
Lemma~\ref{lem:exponential-sums}\textup{(a)} 
with $\delta=\frac14$, we conclude that each of the two blocks contributes $O(1)$.
By \eqref{central}, $|\widetilde G_{r,m}|\sim\sqrt{2r}$, and hence
\[
\frac{\widetilde G_{r,m-s}}{\widetilde G_{r,m}}
=
1+
\frac{\widetilde G_{r,m-s}-\widetilde G_{r,m}}
     {\widetilde G_{r,m}}
=
1+O_R(r^{-1/2}),
\]
uniformly for $0\le s\le R\sqrt r$.
Substituting this estimate into the preceding ratio gives
$F_{r,3_1}(x)\longrightarrow e^{-6\pi i x^2}=G_{6i}(x)$
for every fixed $x\in\mathbb R_{\geq 0}$.
\end{proof}

\subsection{Proof of Theorem~\ref{thm:quantum-trefoil-figure8}}
By Remark~\ref{rem:mirror} it suffices to verify
 the hypotheses of Theorem~\ref{thm:gluing-criterion} for the right-handed trefoil.

We apply Theorem~\ref{thm:gluing-criterion} with
$K_1=4_1$, $K_2=3_1$, $z_1=2\sqrt3$, and $z_2=6i$.
By Lemmas~\ref{lem:top} and~\ref{lem:Gcentral}, hypothesis~(a) of
Theorem~\ref{thm:gluing-criterion} holds, since
$\operatorname{Vol}(E_{3_1})=0$.
Moreover, Lemma~\ref{lem:Gcentral} gives the uniform boundedness of
$F_{r,3_1}$ and its pointwise convergence to $G_{6i}$, so
hypothesis~(c) of Theorem~\ref{thm:gluing-criterion} holds.
Finally, Lemma~\ref{lem:quantitative-figure8} gives
$\|F_{r,4_1}-G_{2\sqrt3}\|_2
=O(r^{-1/2})=o(r^{-1/4})$,
which is hypothesis~\textup{(b)}. The conclusion follows from
Theorem~\ref{thm:gluing-criterion}.
\qed

\medskip

\section {Concluding Remarks} \label{sec:remarks}
 Theorem~\ref{thm:gluing-criterion} and its  natural generalization to any pair of 3-manifolds with one incompressible  boundary torus, where one replaces the colored Jones polynomial by the relative Reshetikhin-Turaev invariants as in
\cite{growth6j}, will  lead to further progress on Conjecture
\ref{eq:DK-conjecture-intro} for closed 3-manifolds with non-trivial toroidal decomposition.  
The argument of Theorem~\ref{thm:gluing-criterion} should also extend to manifolds with an arbitrary finite number of torus boundary components, by replacing the torus TQFT space with the corresponding tensor product and using a multivariable version of the Gaussian approximation considered here. Such a generalization would provide a framework for studying asymptotic additivity under simultaneous gluings along several tori, in the spirit of earlier work on the behavior of Turaev--Viro invariants under toroidal decompositions and gluings. See, for example, \cite{DKGromov, DetcherryKalfagianniMarasinghe}.

\begin{lemma}\label{lem:b-implies-c}
Let \(K\) be a knot satisfying condition \((b)\) of
Theorem~\ref{thm:gluing-criterion}, with parameter \(z\), where
$\Re z>0$.
Then \(K\) also satisfies condition \((c)\), with the same
parameter \(z\).
\end{lemma}

\begin{proof}
Set \(h=r^{-1/2}\). Since \(F_{r,K}\) is constant on each
interval \(I_{r,s}\), while \(G_z\) has bounded derivative, if
\(x\in I_{r,s}\) then
\[
|F_{r,K}(x)-G_z(x)|
\leq \frac{1}{h}\int_{I_{r,s}}
|F_{r,K}(y)-G_z(y)|\,dy+O_z(h).
\]
By the Cauchy--Schwarz inequality,
\[
\frac{1}{h}\int_{I_{r,s}}
|F_{r,K}(y)-G_z(y)|\,dy
\leq r^{1/4}\|F_{r,K}-G_z\|_2.
\]
Outside the union of the intervals \(I_{r,s}\), we have
\(F_{r,K}=0\), while the Gaussian tail is \(O_z(e^{-cr})\) for
some \(c>0\). Hence
\[
\sup_{x\geq 0}|F_{r,K}(x)-G_z(x)|
\leq r^{1/4}\|F_{r,K}-G_z\|_2
+O_z(r^{-1/2})+O_z(e^{-cr}).
\]
Condition {\rm (b)} implies that \(F_{r,K}\) converges
uniformly to \(G_z\). In particular, \(F_{r,K}\)
are uniformly bounded and converge pointwise to \(G_z\), giving  {\rm (c)}.
\end{proof}

The central-color growth condition Theorem~\ref{thm:gluing-criterion}\((a)\) was conjectured
to hold for all hyperbolic knots \cite{DKY2018} and it has already been proved for several families of knots.
For example, Chen and Zhu  proved Theorem~\ref{thm:gluing-criterion}\((a)\) for all twist $J(2,2n)$, for all integers $n\geq 6$
\cite[Theorem 1.2 and Corollary 1.3]{CZ} and Wong proved it for the untwisted Whitehead double of the figure-eight knot \cite[Theorem~2]{WongGeometricDecomposition}

We looked at the simplest twist knot $K_6:=J(2,12)$ treated in \cite{CZ}. With the setting and notation of  Equation \eqref{stateim}
 in the current paper,  for $r=2m+1$, $t=e^{4\pi i/r}$,
and $0\le s\le m-1$ we can compute
 \begin{equation}\label{eq:state}
F_{r,K_6}(x)=
\begin{cases}
\displaystyle (-1)^s\frac{J_{m-s}(K_6;t)}{J_m(K_6;t)},
& x\in I_{r,s},\quad 0\le s\le m-1,\\[8pt]
0, & x\ge m/\sqrt r,
\end{cases}
\end{equation}
where $J_j(K_6;t)=[j] J'_j(K_6;t)$ can be obtained
by \cite[Proposition 2.2, equation (2.9)]{CZ}.
For a fixed $z$ with $\operatorname{Re}z>0$, set
\begin{equation}\label{eq:D}
D_r(z)=r^{1/4}
\left(\int_0^\infty
\left|F_{r,K_6}(x)-e^{-\pi zx^2}\right|^2\,dx
\right)^{1/2},
\end{equation}
We performed numerical computations with the same fixed candidate
$z_1=2.07653-2.00697i$
at the selected odd levels $r\le19999$ listed below. The integral in~\eqref{eq:D} is over the entire half-line. The table values are approximate.
\begin{center}
\begin{tabular}{|c|c|c|c|c|c|c|}
\hline
$r$
  & $1001$ & $3001$ & $5001$
  & $7501$ & $9999$ & $19999$ \\
\hline
$D_r(z_1)$
  & $0.090623$ & $0.068706$ & $0.060442$
  & $0.054603$ & $0.050811$ & $0.042718$ \\
\hline
\end{tabular}
\end{center}
These values suggest that $D_r(z_1)$ decreases toward zero as $r\to\infty$ through the odd integers.
It will be interesting to know which knots satisfy condition Theorem~\ref{thm:gluing-criterion}\((b)\).

\appendix

\section{Figure-eight and Exponential-sum estimates}
\label{app:wong-au}
In this appendix, we state some auxiliary  technical lemmas that
we use in
Sections~\ref{sec:quantum-double-figure8} and \ref{sec:quantum-trefoil-figure8}.
Our first lemma 
follows from properties of the Lobachevsky function, while the second relies  on the analysis
of \cite{WongAu2020}.  

Recall that $r=2m+1$ and
$ t=e^{4\pi i/r}$.
For $0\le s\le m-1$ and $0\le j\le m-s-1$, put
$P_{s,j}
 =
 \prod_{k=1}^{j}
 \left(
 2\cos\frac{4\pi(m-s)}{r}
 -
 2\cos\frac{4\pi k}{r}
 \right)$, where
 $ P_{s,0}=1$.
Thus
$J'_{m-s}(4_1;t)
 =
 \sum_{j=0}^{m-s-1}P_{s,j}.$
We use the scaled variables
$ x:=\frac{s}{r}$,
 and
$ y:=\frac{j}{r}$, where
the relevant pairs $(x,y)$ lie in
\[
 \mathcal A
 =
 \left\{
 (x,y)\in\mathbb R^2:
 0\le x\le\frac12,\quad
 0\le y\le\frac12-x
 \right\}.
\]
Recall the potential $\Phi$ defined in \eqref{eq:Phi}.  The
quantum-factorial estimate gives
\begin{equation}\label{eq:appendix-potential}
 \frac1r\log|P_{s,j}|
 =
 \Phi\left(\frac{s}{r},\frac{j}{r}\right)
 +
 O\left(\frac{\log r}{r}\right),
\end{equation}
uniformly in the admissible integers $s,j$.
The next lemma is used in the proof of
Lemma~\ref{lem:global-domination}.

\begin{lemma}\label{lem:wong-au-full-height}  For every $(x,y)\in\mathcal A$, we have
$ \Phi(x,y)\le V_{4_1}/(4\pi)$. Moreover,  we have $ \Phi(x,y)= V_{4_1}/(4\pi)$
precisely when $(x,y)\in
 \left\{
 \left(0,\frac5{12}\right),
 \left(\frac14,\frac16\right)
 \right\}.$
 \end{lemma}

\begin{proof}
For $(x,y)\in\mathcal A$, set
$A:=2\pi(x+y)$ and $B:=2\pi(y-x)$.
Since $0\le y\le 1/2-x$, we have $0\le A\le\pi$ and
$|B|\le A$.  By \eqref{eq:Phi},
$2\pi\Phi(x,y)=-\Lambda(A)-\Lambda(B)$.
On $(0,\pi)$,
$\Lambda'(\theta)=-\log(2\sin\theta)$
is positive on $(0,\pi/6)\cup(5\pi/6,\pi)$ and negative on
$(\pi/6,5\pi/6)$.  Using the fact that $\Lambda$ is an odd function, we see
that its minimum on $[-\pi,\pi]$ is
$-\Lambda(\pi/6)$ attained exactly at $-\pi/6$ and $5\pi/6$.
Hence,
$ \Phi(x,y)
 \le \frac{\Lambda(\pi/6)}{\pi}
 =\frac{V_{4_1}}{4\pi},$
and equality holds iff $
\Lambda(A)=\Lambda(B)=-\Lambda(\pi/6)$.
Since $A\in[0,\pi]$, for this to happen we must have
$ A=\frac{5\pi}{6}$
 and
$ B\in\left\{-\frac{\pi}{6},\frac{5\pi}{6}\right\}$.
Solving for $(x,y)$ gives, respectively,
$ (x,y)=\left(\frac14,\frac16\right)$ or
 $(x,y)=\left(0,\frac5{12}\right)$.
\end{proof}

{The next lemma is also used in the proof of
Lemma~\ref{lem:global-domination}.}

\begin{lemma}
\label{lem:wong-au-half-color}
There exist $\varepsilon,\gamma,C,D>0$ such that, for all
sufficiently large odd $r$ and every integer $0\le s\le m-1$ satisfying
$\left|\frac{s}{r}-\frac14\right|<\varepsilon$, one has

$$
 \left|J_{m-s}(4_1;t)\right|
 \le
 Cr^D
 e^{
 \left(
 \frac{V_{4_1}}{4\pi}-\gamma
 \right)r
 }.
$$
\end{lemma}
\begin{proof}
{Set $N=m=(r-1)/2$ and $n=m-s$.  Then $N+\frac12=r/2$,
$e^{2\pi i/(N+1/2)}=t$, and the color ratio used by Wong--Au is
$\sigma_r:=\frac{n}{N+1/2}
 =\frac{2n}{r}
 =1-\frac1r-\frac{2s}{r}$.
 
 By \cite[Lemma 2]{WongAu2020}, there exist constants
\(\rho>0\) and \(k\in(0,1)\), with \(k\) independent of the
limiting color ratio, such that the following holds. For every
sequence of odd integers \(r_\nu=2N_\nu+1\to\infty\) and every
sequence of colors \(n_\nu\) satisfying
\[
\frac{n_\nu}{N_\nu+1/2}\longrightarrow \sigma,
\qquad
\left|\sigma-\frac12\right|<\rho,
\]
we have
  \begin{equation}\label{eq:WA-sequential-gap}
 \limsup_{\nu\to\infty}
 \frac{4\pi}{r_\nu}
 \log\left|J'_{n_\nu}(4_1;e^{4\pi i/r_\nu})\right|
 \le kV_{4_1}.
\end{equation}

Fix $0<\eta<\rho$ and put
$\gamma=(1-k)V_{4_1}/(8\pi)$.  We claim that, for all sufficiently
large odd $r$ and every color satisfying
$|\sigma_r-1/2|\le\eta$, one has
\begin{equation}\label{eq:WA-uniform-gap}
 \left|J'_n(4_1;t)\right|
 \le
 e^{\left(\frac{V_{4_1}}{4\pi}-\gamma\right)r}.
\end{equation}
Suppose,  for a contradiction, that this is false and choose a sequence of violating pairs $(r_\nu,n_\nu)$.
After passing to a subsequence if necessary,  compactness gives
$\sigma_{r_\nu}\to\sigma$ with $|\sigma-1/2|\le\eta<\rho$.
The violation of \eqref{eq:WA-uniform-gap} implies
\[
 \limsup_{\nu\to\infty}\frac{4\pi}{r_\nu}
 \log\left|J'_{n_\nu}(4_1;e^{4\pi i/r_\nu})\right|
 \ge \frac{1+k}{2}V_{4_1}>kV_{4_1},
\]
contradicting \eqref{eq:WA-sequential-gap}.  This proves the claim.

Choose $\varepsilon>0$ with $2\varepsilon<\eta$.  If
$|s/r-1/4|<\varepsilon$, then
$
 \left|\frac{2n}{r}-\frac12\right|
 \le \frac1r+2\left|\frac{s}{r}-\frac14\right|
 <\eta$
for all sufficiently large $r$ and  the result
follows from
 \eqref{eq:WA-uniform-gap}.
Finally,
$J_{m-s}=[m-s]J'_{m-s}$ and
$|[m-s]|\le|\sin(2\pi/r)|^{-1}\le C_1r$ and the result follows from \eqref{eq:WA-uniform-gap}.}
\end{proof}

\begin{remark}\label{rem:wong-au-role}
The distinction between
Lemmas~\ref{lem:wong-au-full-height} and
\ref{lem:wong-au-half-color} is important.
Lemma~\ref{lem:wong-au-full-height} concerns the individual Habiro
summands.  It shows that away from neighborhoods of
$ \left(0,\frac5{12}\right)$ 
 and
$ \left(\frac14,\frac16\right)$
there is a uniform exponential gap below the maximal value
$V_{4_1}/(4\pi)$.  Near $(0,5/12)$, the local Gaussian analysis
of Section~\ref{sec:quantum-double-figure8} applies.  Near $(1/4,1/6)$, individual summands may still have full exponential
height, so the potential estimate alone is insufficient.
Lemma~\ref{lem:wong-au-half-color} supplies the necessary cancellation
after all the summands are summed to form the colored Jones
polynomial.
\end{remark}
The following lemma gives the two exponential-sum estimates used in the
proof of Lemma~\ref{lem:Gcentral}.

\begin{lemma}\label{lem:exponential-sums}
We have the following:
\begin{enumerate}
\item[(a)] Let \(m_1<m_2\) be integers, let \(0<\delta\leq\tfrac12\),
and let \(\phi:\mathbb Z\cap[m_1,m_2]\to\mathbb R\). Suppose the differences
$ d_\ell:=\phi(\ell+1)-\phi(\ell),\qquad m_1\leq\ell<m_2$ 
are monotone and there is an integer $k$ so that  \(k+\delta\leq d_\ell\leq k+1-\delta\) for all $m_1\leq \ell<m_2$. Then we have
\[
 \left|\sum_{\ell=m_1}^{m_2} e^{2\pi i\phi(\ell)}\right|
 \leq\delta^{-1}.
\]
\item[(b)] Given \(\alpha\geq1\),  an integer   \(m\geq 1\)  and  \(0<\delta<\tfrac12\), there is a constant $C:=C(\alpha)>0$,   such that if a function 
\(\phi\in C^2([1,m];\mathbb R)\) satisfies
\[
 \delta^2\leq|\phi''(x)|\leq\alpha\delta^2
 \qquad(1\leq x\leq m),
\]
then we have
\[
 \left|\sum_{\ell=1}^{m}e^{2\pi i\phi(\ell)}\right|
 \leq C(\alpha)\left(m\delta+\frac1\delta\right).
\]
\end{enumerate}
\end{lemma}

\begin{proof}
By assumption, $k+\delta\leq d_\ell\leq k+1-\delta$ with $\delta>0$, so $d_\ell\notin\mathbb Z$ and hence $e^{2\pi i d_\ell}\neq 1$. Thus we can write
\begin{align*}
e^{2\pi i\phi(\ell)}
&=\frac{e^{2\pi i\phi(\ell)}-e^{2\pi i\phi(\ell+1)}}
{1-e^{2\pi i d_\ell}}
=\frac{i e^{-\pi i d_\ell}}{2\sin(\pi d_\ell)}
\left(e^{2\pi i\phi(\ell)}-e^{2\pi i\phi(\ell+1)}\right)\\
&=\frac12\left(1+i\cot(\pi d_\ell)\right)
\left(e^{2\pi i\phi(\ell)}-e^{2\pi i\phi(\ell+1)}\right),
\end{align*}
where the last equality follows since
$e^{-i\theta}=\cos\theta-i\sin\theta$.

Summing over \(\ell=m_1,\ldots,m_2-1\) and adding the term
\(e^{2\pi i\phi(m_2)}\), we obtain
\begin{align*}
\sum_{\ell=m_1}^{m_2}e^{2\pi i\phi(\ell)}
={}&\frac{1+i\cot(\pi d_{m_1})}{2}e^{2\pi i\phi(m_1)}
+\frac{1-i\cot(\pi d_{m_2-1})}{2}e^{2\pi i\phi(m_2)}\\
&+\frac{i}{2}\sum_{\ell=m_1+1}^{m_2-1}
\bigl(\cot(\pi d_\ell)-\cot(\pi d_{\ell-1})\bigr)
e^{2\pi i\phi(\ell)}.
\end{align*}
To bound the endpoint terms, notice that since \(d_\ell\in[k+\delta,k+1-\delta]\), we have
\[
\left|\frac{1\pm i\cot(\pi d_\ell)}{2}\right|
=\frac{1}{2|\sin(\pi d_\ell)|}
\leq \frac{1}{2\sin(\pi\delta)},
\]
where the last inequality follows from $d_\ell-k\in[\delta,1-\delta]$ and the fact that
$\sin(\pi x)\geq \sin(\pi\delta),
\qquad x\in[\delta,1-\delta]$.

To bound the remaining terms of the sum, recall that the sequence \(d_\ell\) is monotonic. Since
\(t\mapsto\cot(\pi t)\) is decreasing on \((k,k+1)\), it follows 
that  \(\cot(\pi d_\ell)\) is monotonic. Hence we can write

\[
\begin{aligned}
\sum_{\ell=m_1+1}^{m_2-1}
\left|\cot(\pi d_\ell)-\cot(\pi d_{\ell-1})\right|
&=
\left|\cot(\pi d_{m_2-1})-\cot(\pi d_{m_1})\right|\\
&\leq \cot(\pi\delta)-\cot(\pi(1-\delta))=2\cot(\pi\delta),
\end{aligned}
\]
where the inequality follows since
\(k+\delta\leq d_\ell\leq k+1-\delta\) and
\(t\mapsto\cot(\pi t)\) is decreasing on \((k,k+1)\) and has period \(1\).
Now using the above estimates  we obtain
$$
\begin{aligned}
\left|\sum_{\ell=m_1}^{m_2}e^{2\pi i\phi(\ell)}\right| \leq \frac{1}{\sin(\pi\delta)}
     +\cot(\pi\delta)\leq \frac{2}{\sin(\pi\delta)}
\leq \frac{1}{\delta},
\end{aligned}
$$
where the last inequality follows from
\(\sin(\pi\delta)\geq 2\delta\) for
\(0<\delta\leq\tfrac12\), since $\sin x$ is concave on $[0,\pi/2]$ and lies above the chord joining $(0,0)$ to $(\pi/2,1)$.
This proves part (a).

\medskip

For part  \((b)\),  if  \(m=1\) the result is clear, so assume \(m\geq2\). 
Since \(\phi''\)
is continuous and nonzero, it has a constant sign.  Hence, replacing \(\phi\) by
\(-\phi\) if necessary, we may assume
$ \delta^2\leq\phi''(x)\leq\alpha\delta^2$.
We claim that the sequence $ d_\ell:=\phi(\ell+1)-\phi(\ell)$,  \(1\leq\ell<m\), is increasing.
Indeed for   \(1\leq\ell<m-1\), we have
\[
 d_{\ell+1}-d_\ell
 =\int_0^1\int_0^1\phi''(\ell+u+v)\,du\,dv,
\]
and therefore
$0< \delta^2\leq d_{\ell+1}-d_\ell\leq\alpha\delta^2$.
Hence any distinct terms of the sequence $d_\ell$ lie at least
\(\delta^2\) apart, and $d_{m-1}-d_1\leq \alpha m\delta^2$.

We split the terms with $1\leq\ell<m$ into two parts, and treat the term \(\ell=m\) separately. The first sum, say $\Sigma_1$, is over
indices $\ell$ for which \(d_\ell\) is within distance \(\delta\) of an integer \(k\), and we estimate these indices by grouping them according to \(k\). The second sum, say $\Sigma_2$, is over the remaining indices, for which \(d_\ell\) is at least
distance \(\delta\) from every integer. 

\smallskip

\noindent \underline{ Estimate of $|\Sigma_1|$:} Since  the values \(d_\ell\)  are at least \(\delta^2\) apart,
for any integer \(k\), the interval
$(k-\delta,k+\delta)$ can contain at most $1+\frac{2\delta}{\delta^2}=1+\frac{2}{\delta}$ of the $d_\ell$.
On the other hand, since $d_{m-1}-d_1\leq \alpha m\delta^2$, the interval $[d_1-\delta,d_{m-1}+\delta]$ has length at most
\[
d_{m-1}-d_1+2\delta
\leq \alpha m\delta^2+2\delta
<\alpha m\delta^2+1,
\]
since $\delta<1/2$,
and therefore contains at most
$\alpha m\delta^2+2$
integers. It follows that
$ \left| \Sigma_1 \right| \leq (\alpha m\delta^2+2)\left(1+\frac2\delta\right)$.

\smallskip
\noindent \underline{ Estimate of $|\Sigma_2|$:}  Each  \(d_\ell\) that contributes to $\Sigma_2$ lies in
an interval
$ [k+\delta,k+1-\delta]$, for some $k\in {\mathbb Z}$. Since the \(d_\ell\) are increasing, the indices corresponding to a fixed $k$ are consecutive.
So by part (a) the contribution of the interval $ [k+\delta,k+1-\delta]$ to $\Sigma_2$ is bounded above by  \(\delta^{-1}\).
If a group consists of a single index, its contribution has absolute
value \(1\leq\delta^{-1}\), so the same bound holds.
By our earlier discussion, there are at most \(\alpha m\delta^2+2\) such  integers $k$.
Hence $|\Sigma_2|$ is bounded by
$
 (\alpha m\delta^2+2)\delta^{-1}$.

Finally, the term with \(\ell=m\) has absolute value \(1\). Combining all the estimates  we get
$$
 \left|\sum_{\ell=1}^{m}e^{2\pi i\phi(\ell)}\right|
 \leq 1+(\alpha m\delta^2+2)\left(1+\frac3\delta\right)
 \leq C(\alpha)\left(m\delta+\frac1\delta\right),
$$
where the last inequality uses \(0<\delta<\tfrac12\). This proves part (b).
\end{proof}

\bibliographystyle{plain}
\bibliography{biblio}

\bigskip
\noindent Department of Mathematics, Michigan State University, East Lansing, MI, 48824, USA

\noindent Email address: \texttt{kalfagia@msu.edu}

\medskip
\noindent Department of Mathematics, Michigan State University, East Lansing, MI, 48824, USA

\noindent Email address: \texttt{marasin1@msu.edu}

\medskip
\noindent Department of Mathematics, Yale University, New Haven, CT 06520, USA

\noindent Email address: \texttt{kaho.wong@yale.edu}

\end{document}